\documentclass[preprint,12pt]{elsarticle}

\usepackage[top=30mm, bottom=25mm, left=25mm, right=30mm,includehead=true,includefoot=true]{geometry}
\usepackage{amsmath,amssymb,amsfonts,amsthm,mathtools}
\usepackage{graphicx}
\usepackage{float}
\usepackage{booktabs}
\usepackage{enumitem}
\usepackage[dvipsnames]{xcolor}
\usepackage{hyperref}
\hypersetup{colorlinks, citecolor=Violet, linkcolor=Red, urlcolor=Blue}

\graphicspath{{figures/}}
\numberwithin{equation}{section}

\newcommand{\kp}{\varkappa}
\newcommand{\one}{\mathbf{1}}
\DeclareMathOperator{\diag}{diag}

\theoremstyle{plain}
\newtheorem{prop}{Proposition}[section]
\newtheorem{theorem}{Theorem}[section]
\theoremstyle{definition}
\newtheorem{example}{Example}
\theoremstyle{remark}
\newtheorem{remark}{Remark}[section]

\journal{Journal}

\begin{document}
\begin{frontmatter}

\title{An integral collocation matrix method for continuous population models across saddle-node and Hopf bifurcations}

\author[label1]{Beyza \c{C}etin}
\ead{bc2mq@mst.edu}
\author[label1]{Jack Coleman}
\ead{jlcc7w@mst.edu}
\author[label1]{Md. Mutakabbir Khan}
\ead{mkbht@mst.edu}
\address[label1]{Department of Mathematics and Statistics, Missouri University of Science and Technology, Rolla, MO, USA}

\begin{abstract}
Continuous population models depend on parameters such as harvesting effort and carrying capacity, and their qualitative behaviour changes at bifurcation values where equilibria lose hyperbolicity. A numerical method used to explore such models must therefore remain accurate below, at, and beyond these values. In this study, we develop an integral collocation matrix method for parameter-dependent population models of single and interacting species. The first derivative of the unknown solution is expanded in Boubaker polynomials and the solution is recovered by exact integration, so that the initial conditions are built into the approximation and the model parameters enter only through the evaluation of the right-hand side. The models are reduced to systems of nonlinear algebraic equations at collocation points, and a residual-based error estimation is presented. The logistic model and the Lotka--Volterra model are embedded in two biologically standard families: the logistic model with constant-yield harvesting, which undergoes a saddle-node bifurcation, and the Rosenzweig--MacArthur predator--prey model, which undergoes a transcritical and a supercritical Hopf bifurcation. For both families, the bifurcations are established analytically.  Numerical experiments show that the method compares favourably with existing approaches in the literature for the classical models and maintains comparable short-time accuracy below, at, and beyond the bifurcation values. A piecewise version of the method reproduces the long-time dynamics, including extinction times, critical slowing down, and the period and amplitude of the limit cycle, with errors of order $10^{-9}$ or smaller.
\end{abstract}


\end{frontmatter}

\section{Introduction}\label{sec:intro}

Nonlinear differential equations play a fundamental role in various fields, including physics \cite{b5}, engineering \cite{b7,b8}, economics \cite{b10}, and applied mathematics \cite{b1,b2}, but they play a central role in describing the evolution and interactions of biological populations \cite{b3,b4}. Problems in biology are often modelled with the help of nonlinear systems \cite{Murray2002}. Due to the complexity of the biological models, exact analytical solutions are not always available. Consequently, various numerical methods have been developed to approximate solutions of nonlinear differential equations, including the homotopy perturbation method \cite{b11,b26}, the Legendre--Gauss collocation method \cite{b12} and the Bernstein collocation method \cite{b13}.

Mathematical models play a significant role in population biology. Population dynamics are influenced by several biological factors, including reproduction, mortality, resource availability, and interactions between species. In the continuous-time framework, the population size of a species changes continuously in time, and the most common approach to modelling focuses on the interaction between a species and its environment. The simplest single-species model is the logistic growth model \cite{Murray2002}
\begin{equation}\label{eq:logistic}
\begin{cases}
\dfrac{d\rho}{d\kp}=r\rho\Big(1-\dfrac{\rho}{K}\Big), & 0\le \kp\le T,\\[1.5ex]
\rho(0)=\lambda,
\end{cases}
\end{equation}
where $\rho(\kp)$ denotes the population at time $\kp$, $r$ is the intrinsic growth rate and $K$ is the carrying capacity. For two interacting species, the classical Lotka--Volterra predator-prey model is given by \cite{b14,b15}
\begin{equation}\label{eq:lv}
\begin{cases}
\dfrac{d\rho_1}{d\kp}=\rho_1(a-b\rho_2),\\[1.5ex]
\dfrac{d\rho_2}{d\kp}=\rho_2(c\rho_1-d),\\[1.5ex]
\rho_1(0)=\lambda_1,\quad \rho_2(0)=\lambda_2,
\end{cases}
\end{equation}
where $\rho_1(\kp)$ and $\rho_2(\kp)$ are the prey and predator populations and $a,b,c,d$ are positive parameters. For positive initial conditions, non-equilibrium solutions of \eqref{eq:lv} are periodic and lie on closed trajectories, although their time-dependent expressions are generally not available in elementary closed form. Approximate solutions of \eqref{eq:logistic} and \eqref{eq:lv} have been obtained by the Bessel collocation method \cite{b18}, a Galerkin-like approach \cite{b22}, the Pell--Lucas collocation method \cite{b23}, the decomposition method \cite{b27}, the homotopy perturbation method \cite{b26}, the rational Chebyshev collocation method \cite{Ramadan2019,AbdElSalam2021} and a nonstandard finite-difference scheme \cite{b28}.

In applications, the parameters of a population model are rarely fixed. Harvesting effort, enrichment of the environment and predator handling time all vary, and the biologically relevant question is how the dynamics change with them. Such changes occur at bifurcation values. Harvesting a logistic population at a constant rate leads to a saddle-node bifurcation beyond which the population collapses in finite time, and enriching the prey environment of a predator--prey system with a saturating functional response can destabilize the coexistence equilibrium through a Hopf bifurcation, producing sustained population oscillations. This phenomenon is known as the paradox of enrichment \cite{RM1963,Rosenzweig1971}. However, the classical models \eqref{eq:logistic} and \eqref{eq:lv} do not exhibit the saddle-node and Hopf bifurcations considered here. The unharvested logistic model does not exhibit a saddle-node bifurcation for positive growth rates, while the interior equilibrium of the classical Lotka-Volterra model is a neutrally stable center. The classical logistic model can be embedded in a harvesting-dependent family, while the Lotka--Volterra model can be recovered as a limiting case of the Rosenzweig--MacArthur model. These extended models exhibit the saddle-node, transcritical, and Hopf bifurcations considered in this study. A numerical method used to study these families should remain accurate below, at, and beyond the bifurcation values, where equilibria lose hyperbolicity, while allowing efficient numerical investigations over a range of parameter values.

These requirements motivate the method of this paper. The collocation methods in \cite{b18,b22,b23} expand the unknown solution itself and impose the initial conditions by replacing rows of the resulting algebraic system. Here, instead, the first derivative of the solution is expanded in Boubaker polynomials and the solution is recovered by exact integration. This integral-based Boubaker approach was developed in \cite{YC2024,YC2025,YC2026} for multi-pantograph delay differential equations, a single-degree-of-freedom system and Lane--Emden equations arising in astrophysics. Here, we extend this formulation to parameter-dependent population models. Integral reformulations are known to improve the stability of spectral methods \cite{ElGendi1969,Greengard1991}, and operational matrices of integration for Boubaker polynomials have been used for fractional differential equations \cite{Bolandtalat2016}. In the present formulation, the initial conditions are incorporated directly into the integral representation and are therefore satisfied exactly. Parameter dependence enters through the nonlinear model equations and their Jacobians. To the best of our knowledge, this is the first application of the integral-based Boubaker collocation approach to continuous population models, with particular emphasis on its accuracy across bifurcation thresholds and its ability to reproduce the associated long-time dynamics. The saddle-node, transcritical and Hopf bifurcations are established analytically, and the method is tested systematically below, at and beyond the bifurcation values, both on short intervals and over the long-time dynamics that the bifurcations produce. 

The contributions of this paper are as follows.
\begin{enumerate}[label=(\roman*)]
\item The logistic and Lotka--Volterra models are embedded in the harvested logistic and Rosenzweig--MacArthur families, and a saddle-node, a transcritical and a supercritical Hopf bifurcation are established analytically (Section~\ref{sec:models}).
\item The integral collocation matrix method of \cite{YC2024,YC2025,YC2026}, with Boubaker polynomials as the basis, is formulated for the parameter-dependent population models considered here, with the initial conditions built into the approximation (Section~\ref{sec:method}).
\item A residual-based error-correction procedure and a finite-time a posteriori error bound for the method are presented (Section~\ref{sec:error}).
\item For the classical models, the method is compared with existing methods in the literature over short-time intervals (Section~\ref{sec:results}), and for the extended families it is tested below, at and beyond the bifurcation values (Section~\ref{sec:bif-results}).
\item A piecewise version of the method is used to resolve the long-time dynamics across the bifurcations: finite-time extinction, critical slowing down, and the period and amplitude of the limit cycle (Section~\ref{sec:longtime}).
\end{enumerate}
Section~\ref{sec:conclusion} concludes the paper.

\section{Population models and their bifurcations}\label{sec:models}

In this section, we introduce two biologically standard
extensions of the classical population models and analyze
their bifurcation structures. The harvested logistic model
recovers the classical logistic equation when the harvesting
rate vanishes, while the Rosenzweig--MacArthur model
approaches the classical Lotka--Volterra system in the
joint limit $h\to0$ and $K\to\infty$. These extended models
provide the framework for investigating saddle-node,
transcritical, and Hopf bifurcations, and are subsequently
approximated using the integral collocation matrix method
developed in Section~\ref{sec:method}.

\subsection{Single species: logistic growth with harvesting}\label{subsec:harv}

Model \eqref{eq:logistic} is extended by constant-yield harvesting,
\begin{equation}\label{eq:harv}
\frac{d\rho}{d\kp}=f(\rho;H):=r\rho\Big(1-\frac{\rho}{K}\Big)-H,\qquad \rho(0)=\lambda,\qquad H\ge 0,
\end{equation}
which reduces to \eqref{eq:logistic} at $H=0$. Equilibria satisfy $\rho^2-K\rho+KH/r=0$, that is,
\begin{equation}\label{eq:harv-eq}
\rho_\pm=\frac{K}{2}\pm\sqrt{D},\qquad D=\frac{K^2}{4}-\frac{KH}{r}.
\end{equation}

\begin{prop}\label{prop:sn}
Let $H_{SN}=rK/4$. For $0\le H<H_{SN}$, model \eqref{eq:harv} has two equilibria: $\rho_+$ is asymptotically stable and $\rho_-$ is unstable, and $\rho_-$ is the extinction threshold. At $H=H_{SN}$ they merge at $\rho=K/2$ through a saddle-node bifurcation. For $H>H_{\mathrm{SN}}$, no equilibrium exists, and every solution with a positive initial population $\lambda>0$ reaches $\rho=0$ in finite time.
\end{prop}

\begin{proof}
Since $f_\rho(\rho_\pm;H)=\mp 2r\sqrt{D}/K$, the stability claims hold for $D>0$. At $(\rho,H)=(K/2,H_{SN})$ one has $f=f_\rho=0$, $f_H=-1\neq 0$ and $f_{\rho\rho}=-2r/K\neq 0$, which are the Sotomayor conditions for a saddle-node bifurcation. For $H>H_{SN}$, $f(\rho;H)\le rK/4-H<0$ for all $\rho$, so $\rho$ decreases at a rate bounded away from zero.
\end{proof}

With $\alpha=r/K$ and $u_0=\lambda-K/2$, model \eqref{eq:harv} is a Riccati equation with constant coefficients, and its exact solution is given by
\begin{equation}\label{eq:harv-exact}
\rho(\kp)=\frac{K}{2}+
\begin{cases}
\delta\,\dfrac{u_0+\delta\tanh(\alpha\delta\kp)}{\delta+u_0\tanh(\alpha\delta\kp)}, & D=\delta^2>0,\\[2.5ex]
\dfrac{u_0}{1+\alpha u_0\kp}, & D=0,\\[2.5ex]
\omega\,\dfrac{u_0-\omega\tan(\alpha\omega\kp)}{\omega+u_0\tan(\alpha\omega\kp)}, & D=-\omega^2<0.
\end{cases}
\end{equation}
For $H>H_{SN}$, the extinction time is $\kp_{\mathrm{ext}}=\theta/(\alpha\omega)$, where $\theta\in(0,\pi)$ satisfies $\tan\theta=\omega\lambda/\big(K(H/r-\lambda/2)\big)$. For $r=K=1$ and $\lambda=2$, the data used for the numerical experiments in Sections~\ref{sec:results} and~\ref{sec:bif-results}, one has $H_{SN}=0.25$ and $\kp_{\mathrm{ext}}=11.507$ for $H=0.3$ and $5.757$ for $H=0.4$. At $H=H_{SN}$ the exponential approach to equilibrium is replaced by the algebraic decay $\rho(\kp)=1/2+1.5/(1+1.5\kp)$. The exact solution \eqref{eq:harv-exact} is used as the reference in Section~\ref{subsec:res-sn}.

\subsection{Interacting species: the Rosenzweig--MacArthur model}\label{subsec:rm}

Model \eqref{eq:lv} is extended by logistic prey growth and a Holling type II functional response (the Rosenzweig--MacArthur model \cite{RM1963,M02}),
\begin{equation}\label{eq:rm}
\frac{d\rho_1}{d\kp}=a\rho_1\Big(1-\frac{\rho_1}{K}\Big)-\frac{b\rho_1\rho_2}{1+h\rho_1},\qquad
\frac{d\rho_2}{d\kp}=\frac{c\rho_1\rho_2}{1+h\rho_1}-d\rho_2,
\end{equation}
where $K$ is the prey carrying capacity and $h\ge 0$ the handling time. Model \eqref{eq:lv} is recovered as $h=0$ and $K\to\infty$. Assume $c>dh$. Model \eqref{eq:rm} has the equilibria $E_0=(0,0)$, $E_1=(K,0)$ and $E^*=(\rho_1^*,\rho_2^*)$ with
\[
\rho_1^*=\frac{d}{c-dh},\qquad \rho_2^*=\frac{a}{b}\Big(1-\frac{\rho_1^*}{K}\Big)(1+h\rho_1^*).
\]

\begin{prop}\label{prop:hopf}
Let $K_T=\rho_1^*$ and $K_H=\dfrac{c+dh}{h(c-dh)}$, where $h>0$.
\begin{enumerate}
\item[(i)] For $K<K_T$, $E^*$ is not positive and $E_1$ is stable. At $K=K_T$, $E^*$ and $E_1$ exchange stability through a transcritical bifurcation.
\item[(ii)] For $K_T<K<K_H$, $E^*$ is locally asymptotically stable.
\item[(iii)] At $K=K_H$, $E^*$ undergoes a supercritical Hopf bifurcation. For $K>K_H$, $E^*$ is unstable and is surrounded by a unique, orbitally stable limit cycle.
\end{enumerate}
\end{prop}

\begin{proof}
At $E^*$,
\[
J(E^*)=\begin{pmatrix}
\dfrac{a\rho_1^*(hK-1-2h\rho_1^*)}{K(1+h\rho_1^*)} & -\dfrac{b\rho_1^*}{1+h\rho_1^*}\\[2.5ex]
\dfrac{c\rho_2^*}{(1+h\rho_1^*)^2} & 0
\end{pmatrix},\qquad
\det J(E^*)=\frac{bc\,\rho_1^*\rho_2^*}{(1+h\rho_1^*)^3}.
\]
For $K>K_T$, $\rho_2^*>0$ and $\det J>0$, so stability is decided by $\operatorname{tr}J$, which is negative for $K<(1+2h\rho_1^*)/h=K_H$ and positive for $K>K_H$; this gives (ii). At $K=K_T$, $\rho_2^*=0$ and $\det J=0$, and the predator eigenvalue $cK/(1+hK)-d$ of $J(E_1)$ changes sign, which gives (i). At $K=K_H$, $\operatorname{tr}J=0$, $\det J=\omega_0^2>0$, and
\[
\frac{d}{dK}\operatorname{tr}J\Big|_{K=K_H}=\frac{ah\rho_1^*}{K_H(1+h\rho_1^*)}>0,
\]
so the eigenvalues cross the imaginary axis transversally. To determine the direction of the bifurcation, let $p=1+h\rho_1^*$ and $q=1+2h\rho_1^*$, so that $K_H=q/h$. At $K=K_H$,
\[
\rho_2^*=\frac{ap^2}{bq},\qquad
J_{12}=-\frac{b\rho_1^*}{p},\qquad
J_{21}=\frac{ac}{bq},\qquad
\omega_0^2=-J_{12}J_{21}=\frac{ad}{q}.
\]
Denote by $F_1,F_2$ the right-hand sides of \eqref{eq:rm} and by $F_{i,jk}$, $F_{i,jkl}$ their partial derivatives with respect to $\rho_j,\rho_k,\rho_l$ at $E^*$ and $K=K_H$. Since $F_1$ and $F_2$ are linear in $\rho_2$, all derivatives of order two or more in $\rho_2$ vanish, and the remaining ones are
\begin{gather*}
F_{1,11}=-\frac{2ah^2\rho_1^*}{pq},\qquad
F_{1,111}=-\frac{6ah^2}{p^2q},\qquad
F_{1,12}=-\frac{b}{p^2},\\
F_{2,11}=-\frac{2ach}{bpq},\qquad
F_{2,12}=\frac{c}{p^2},\qquad
F_{2,112}=-\frac{2ch}{p^3}.
\end{gather*}
The change of variables $\rho_1=\rho_1^*+u$, $\rho_2=\rho_2^*+sv$ with $s=-\omega_0/J_{12}=\omega_0p/(b\rho_1^*)$ brings the linear part to $\begin{psmallmatrix}0&-\omega_0\\ \omega_0&0\end{psmallmatrix}$. In these coordinates the formula of Guckenheimer and Holmes \cite[Section 3.4]{GH1983} reduces to
\[
16\,\ell_1=F_{1,111}+F_{2,112}+\frac{1}{\omega_0}\Big[sF_{1,12}F_{1,11}-\frac{1}{s}\big(F_{2,12}+F_{1,11}\big)F_{2,11}\Big],
\]
and substituting the derivatives gives
\begin{equation}\label{eq:l1}
\ell_1=-\frac{ah^2}{4(1+h\rho_1^*)(1+2h\rho_1^*)}<0
\end{equation}
for all admissible parameters ($a,b,c,d,h>0$, $c>dh$). Hence the Hopf bifurcation is supercritical. Although the magnitude of $\ell_1$ depends on the scaling of $(u,v)$, its sign does not; with the scaling above, $u$ is the deviation of the prey from $\rho_1^*$. Uniqueness of the cycle for $K>K_H$ follows from Cheng \cite{M01}.
\end{proof}

Since $u=\rho_1-\rho_1^*$, the normal form also predicts the prey half-amplitude of the emerging cycle. With $\mu(K)=\tfrac12\operatorname{tr}J(E^*)$, one has $\mu'(K_H)=ah^2\rho_1^*/(2pq)$, and therefore
\begin{equation}\label{eq:amp}
\text{half-amplitude}\approx\sqrt{-\frac{\mu'(K_H)}{\ell_1}\,(K-K_H)}=\sqrt{2\rho_1^*\,(K-K_H)},\qquad K\to K_H^+,
\end{equation}
while the period tends to $2\pi/\omega_0=2\pi\sqrt{q/(ad)}$.

For $a=b=c=d=1$ and $h=1/2$, the parameters used in Section \ref{sec:bif-results} and~\ref{sec:longtime}, one obtains $\rho_1^*=2$, $K_T=2$ and $K_H=6$. At $K_H$, $\rho_2^*=4/3$, $\omega_0=1/\sqrt3$, $\ell_1=-1/96$ by \eqref{eq:l1}, and the period of the emerging cycle is $2\pi\sqrt3\approx10.88$. By \eqref{eq:amp}, the prey half-amplitude grows as $2\sqrt{K-K_H}$; this prediction is tested numerically in Section \ref{sec:longtime} (Table \ref{tab:cycle}). Increasing $K$ thus destabilizes the coexistence equilibrium (the paradox of enrichment \cite{Rosenzweig1971}). As $h\to0^+$, the Hopf bifurcation threshold satisfies
\[
K_H=\frac{c+dh}{h(c-dh)}
\longrightarrow\infty.
\]
For fixed finite $K$, the limit $h\to0$ removes the saturation in the functional response but retains logistic prey growth.

\begin{figure}[H]
\centering
\includegraphics[width=\textwidth]{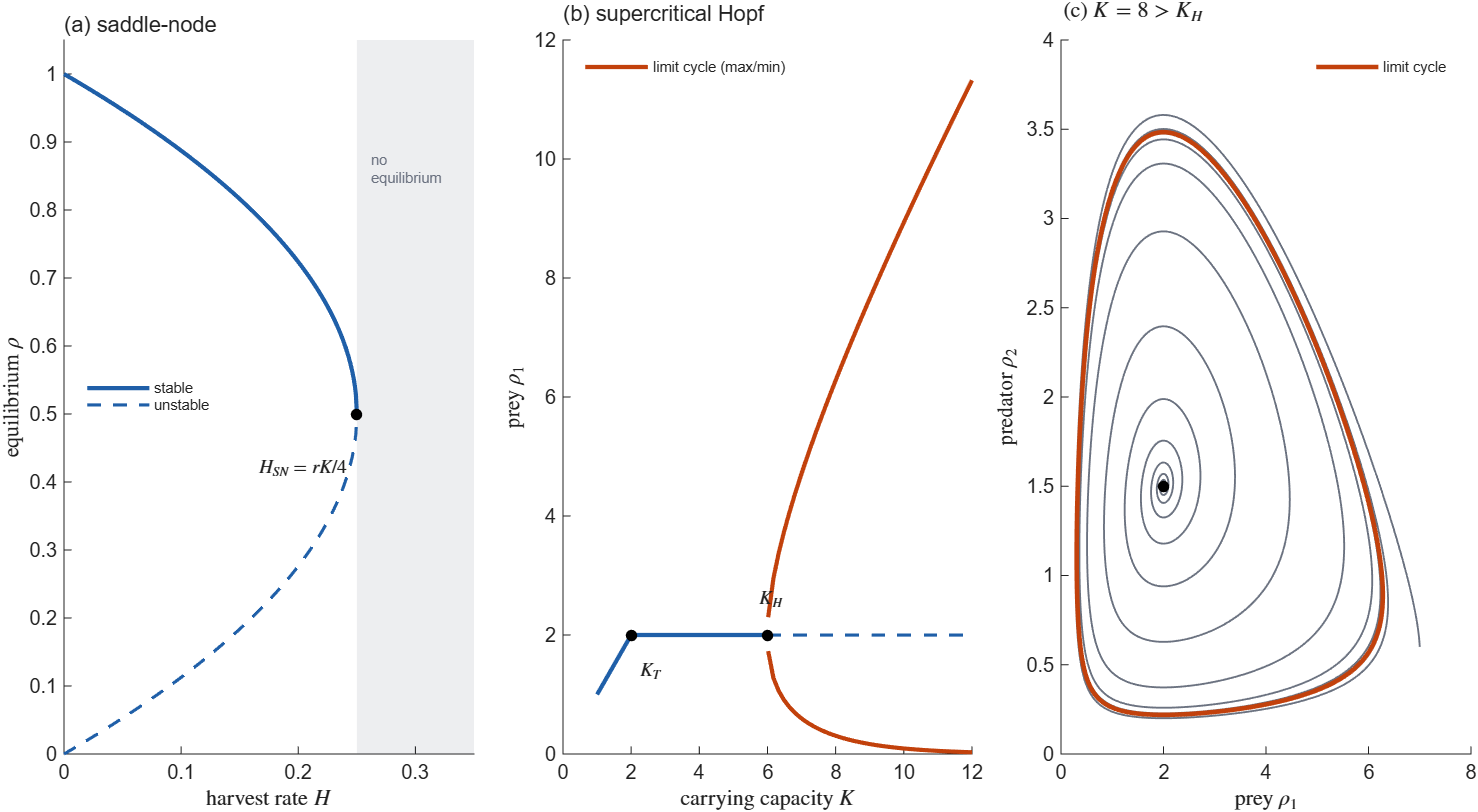}
\caption{(a) Saddle-node bifurcation of model \eqref{eq:harv} at $H_{SN}=rK/4$ ($r=K=1$). (b) Bifurcation diagram of model \eqref{eq:rm} in $K$ ($a=b=c=d=1$, $h=1/2$): transcritical point $K_T=2$, Hopf point $K_H=6$, and the maximum and minimum prey density on the stable limit cycle. (c) Phase portrait at $K=8$: orbits starting inside and outside converge to the limit cycle.}\label{fig:bif}
\end{figure}

The classical Lotka--Volterra system is recovered in the joint limit $h\to0$ and $K\to\infty$, with the remaining parameters fixed. In this limiting system, the positive coexistence equilibrium is a center surrounded by a continuum of closed orbits, rather than an isolated attracting limit cycle. Figure~\ref{fig:bif} illustrates the saddle-node, transcritical and Hopf bifurcations and the resulting periodic dynamics.

\section{Integral collocation matrix method}\label{sec:method}

In this section, the first derivative of the solution is approximated by Boubaker polynomials, the operational matrices are constructed, and the solution is obtained by exact integration. The method is then written for the two families \eqref{eq:harv} and \eqref{eq:rm}.

\subsection{Boubaker polynomials and their matrix form}\label{subsec:boubaker}

The Boubaker polynomials of the first kind are defined by \cite{b30}
\begin{equation}\label{eq:boubaker}
B_0(\kp)=1,\qquad B_n(\kp)=\sum_{w=0}^{\lfloor n/2\rfloor}(-1)^w\,\frac{n-4w}{n-w}\binom{n-w}{w}\kp^{\,n-2w},\quad n\ge 1,
\end{equation}
and satisfy the recurrence relation \cite{b31}
\[
B_n(\kp)=\kp B_{n-1}(\kp)-B_{n-2}(\kp),\qquad n\ge 3,
\]
with $B_1(\kp)=\kp$ and $B_2(\kp)=\kp^2+2$. Let
\begin{gather*}
\mathbf{B}(\kp)=\begin{bmatrix}B_0(\kp) & B_1(\kp) & \dots & B_N(\kp)\end{bmatrix},\\
\mathbf{X}(\kp)=\begin{bmatrix}1 & \kp & \kp^2 & \dots & \kp^N\end{bmatrix}.
\end{gather*}
Then
\begin{equation}\label{eq:BXT}
\mathbf{B}(\kp)=\mathbf{X}(\kp)\mathbf{T},
\end{equation}
where $\mathbf{T}=[t_{k,n}]_{k,n=0}^{N}$ is the upper triangular matrix whose $n$th column contains the coefficients of $B_n$, that is, $t_{0,0}=1$ and, for $n\ge 1$,
\[
t_{n-2w,\,n}=\tau_{n,w}:=(-1)^w\,\frac{n-4w}{n-w}\binom{n-w}{w},\qquad w=0,1,\dots,\lfloor n/2\rfloor,
\]
with all other entries equal to zero. For example, for $N=3$,
\[
\mathbf{T}=\begin{bmatrix}
1 & 0 & 2 & 0\\
0 & 1 & 0 & 1\\
0 & 0 & 1 & 0\\
0 & 0 & 0 & 1
\end{bmatrix}.
\]

\subsection{Integral representation of the solution}\label{subsec:integral}

The starting point of the method is the approximation of the first derivative,
\begin{equation}\label{eq:deriv}
\rho'(\kp)\approx\sum_{n=0}^{N}\sigma_n B_n(\kp)=\mathbf{B}(\kp)\mathbf{A}=\mathbf{X}(\kp)\mathbf{T}\mathbf{A},\qquad
\mathbf{A}=\begin{bmatrix}\sigma_0 & \sigma_1 & \dots & \sigma_N\end{bmatrix}^T.
\end{equation}
Integrating \eqref{eq:deriv} from $0$ to $\kp$ gives
\begin{equation}\label{eq:int1}
\rho(\kp)-\rho(0)=\int_0^{\kp}\mathbf{X}(\nu)\,d\nu\;\mathbf{T}\mathbf{A}
=\begin{bmatrix}\kp & \dfrac{\kp^2}{2} & \dots & \dfrac{\kp^{N+1}}{N+1}\end{bmatrix}\mathbf{T}\mathbf{A}
=\kp\,\mathbf{X}(\kp)\mathbf{H}\mathbf{T}\mathbf{A},
\end{equation}
where $\mathbf{H}=\diag\big(1,\tfrac12,\dots,\tfrac{1}{N+1}\big)$. Using the initial condition $\rho(0)=\lambda$, we obtain
\begin{equation}\label{eq:int2}
\rho(\kp)=\lambda+\kp\,\mathbf{X}(\kp)\mathbf{H}\mathbf{T}\mathbf{A}.
\end{equation}

On the interval $[0,T]$, we use the equally spaced collocation points
\begin{equation}\label{eq:colloc}
\kp_v=\frac{T}{N}v,\qquad v=0,1,\dots,N,
\end{equation}
and define
\[
\mathbf{X}=\begin{bmatrix}\mathbf{X}(\kp_0)\\ \mathbf{X}(\kp_1)\\ \vdots\\ \mathbf{X}(\kp_N)\end{bmatrix},\quad
\bar{\mathbf{X}}=\diag(\kp_0,\dots,\kp_N),\quad
\mathbf{Z}=\bar{\mathbf{X}}\mathbf{X}\mathbf{H}\mathbf{T},\quad
\one=\begin{bmatrix}1 & \dots & 1\end{bmatrix}^T.
\]
Then the values of the solution and of its derivative at the collocation points are
\begin{equation}\label{eq:values}
\boldsymbol{\rho}:=\begin{bmatrix}\rho(\kp_0)\\ \vdots\\ \rho(\kp_N)\end{bmatrix}=\lambda\one+\mathbf{Z}\mathbf{A},\qquad
\boldsymbol{\rho}':=\begin{bmatrix}\rho'(\kp_0)\\ \vdots\\ \rho'(\kp_N)\end{bmatrix}=\mathbf{X}\mathbf{T}\mathbf{A}.
\end{equation}

\begin{remark}\label{rem:integral}
Two properties of \eqref{eq:int2}--\eqref{eq:values} are used throughout. First, the initial condition is built into the integral representation and is therefore satisfied exactly for every coefficient vector $\mathbf{A}$. Consequently, unlike the collocation methods in \cite{b18,b22,b23}, no equation of the algebraic system has to be replaced by the initial condition. Moreover, since $\kp_0=0$ is one of the collocation points, the differential equation is also enforced at the initial point; hence, for a solution of the collocation system, the residual of the approximate solution, that is, the difference between $\rho_N'$ and the right-hand side of the model evaluated at $\rho_N$, vanishes at $\kp=0$ in exact arithmetic. Second, the matrices $\mathbf{X}$, $\mathbf{T}$, $\mathbf{H}$ and $\mathbf{Z}$ do not depend on the model parameters, so they are constructed once and reused when the parameters of the population model are varied.
\end{remark}

\subsection{Single species family}\label{subsec:single}

Substituting \eqref{eq:values} into \eqref{eq:harv} at the collocation points gives
\[
\mathbf{X}\mathbf{T}\mathbf{A}=r\boldsymbol{\rho}-\frac{r}{K}\,\boldsymbol{\rho}\circ\boldsymbol{\rho}-H\one,\qquad \boldsymbol{\rho}=\lambda\one+\mathbf{Z}\mathbf{A},
\]
where $\circ$ denotes the componentwise product. Expanding $\boldsymbol{\rho}\circ\boldsymbol{\rho}=\lambda^2\one+2\lambda\mathbf{Z}\mathbf{A}+\diag(\mathbf{Z}\mathbf{A})\mathbf{Z}\mathbf{A}$ and rearranging, we obtain the fundamental matrix equation
\begin{equation}\label{eq:fund}
\mathbf{W}(\mathbf{A})\,\mathbf{A}=\mathbf{G},
\end{equation}
where
\begin{equation}\label{eq:WG}
\begin{gathered}
\mathbf{W}(\mathbf{A})=\mathbf{X}\mathbf{T}-r\mathbf{Z}+\frac{2r\lambda}{K}\mathbf{Z}+\frac{r}{K}\diag(\mathbf{Z}\mathbf{A})\,\mathbf{Z},\\
\mathbf{G}=\Big(r\lambda-\frac{r\lambda^2}{K}-H\Big)\one.
\end{gathered}
\end{equation}
Equation \eqref{eq:fund} is a system of $N+1$ nonlinear algebraic equations for $\sigma_0,\dots,\sigma_N$. After it is solved, the approximate solution is
\begin{equation}\label{eq:sol-single}
\rho_N(\kp)=\lambda+\kp\,\mathbf{X}(\kp)\mathbf{H}\mathbf{T}\mathbf{A}.
\end{equation}
The logistic model \eqref{eq:logistic} corresponds to $H=0$. The harvesting rate appears only in $\mathbf{G}$, in accordance with Remark~\ref{rem:integral}.

\subsection{Interacting species family}\label{subsec:interacting}

For the two-species families, the derivatives of both populations are approximated as in \eqref{eq:deriv},
\[
\rho_i'(\kp)\approx\mathbf{X}(\kp)\mathbf{T}\mathbf{A}_i,\qquad
\rho_i(\kp)=\lambda_i+\kp\,\mathbf{X}(\kp)\mathbf{H}\mathbf{T}\mathbf{A}_i,
\]
\[
\mathbf{A}_i=\begin{bmatrix}\sigma_{i,0} & \dots & \sigma_{i,N}\end{bmatrix}^T,\quad i=1,2,
\]
so that, at the collocation points,
\begin{equation}\label{eq:values2}
\boldsymbol{\rho}_i=\lambda_i\one+\mathbf{Z}\mathbf{A}_i,\qquad \boldsymbol{\rho}_i'=\mathbf{X}\mathbf{T}\mathbf{A}_i,\qquad i=1,2.
\end{equation}
Substituting \eqref{eq:values2} into \eqref{eq:rm} gives the collocation system
\begin{equation}\label{eq:rm-colloc}
\begin{aligned}
\mathbf{X}\mathbf{T}\mathbf{A}_1&=a\,\boldsymbol{\rho}_1\circ\Big(\one-\frac{\boldsymbol{\rho}_1}{K}\Big)-b\,\mathbf{Q}\,(\boldsymbol{\rho}_1\circ\boldsymbol{\rho}_2),\\
\mathbf{X}\mathbf{T}\mathbf{A}_2&=c\,\mathbf{Q}\,(\boldsymbol{\rho}_1\circ\boldsymbol{\rho}_2)-d\,\boldsymbol{\rho}_2,
\end{aligned}
\qquad \mathbf{Q}=\diag\big(\one+h\boldsymbol{\rho}_1\big)^{-1},
\end{equation}
of $2(N+1)$ nonlinear equations for $\mathbf{A}=[\mathbf{A}_1^T\ \mathbf{A}_2^T]^T$. The rational functional response is evaluated
pointwise at the collocation points, and the parameters $K$ and $h$ enter only through the right-hand side of the model.

For the Lotka--Volterra model \eqref{eq:lv} ($h=0$, $K\to\infty$) the system \eqref{eq:rm-colloc} becomes polynomial and can be written in block matrix form. Let
\[
\bar{\mathbf{X}}\bar{\mathbf{T}}=\begin{bmatrix}\mathbf{X}\mathbf{T} & 0\\ 0 & \mathbf{X}\mathbf{T}\end{bmatrix},\quad
\bar{\mathbf{Z}}=\begin{bmatrix}\mathbf{Z} & 0\\ 0 & \mathbf{Z}\end{bmatrix},
\]
\[
\bar{\mathbf{D}}=\begin{bmatrix}a\mathbf{I} & 0\\ 0 & -d\mathbf{I}\end{bmatrix},\quad
\bar{\mathbf{C}}=\begin{bmatrix}-b\mathbf{I}\\ c\mathbf{I}\end{bmatrix},\quad
\bar{\lambda}=\begin{bmatrix}\lambda_1\one\\ \lambda_2\one\end{bmatrix},
\]
where $\mathbf{I}$ is the identity matrix of order $N+1$. Since
\[
\boldsymbol{\rho}_1\circ\boldsymbol{\rho}_2=\lambda_1\lambda_2\one+\lambda_2\mathbf{Z}\mathbf{A}_1+\lambda_1\mathbf{Z}\mathbf{A}_2+\diag(\mathbf{Z}\mathbf{A}_1)\,\mathbf{Z}\mathbf{A}_2,
\]
the collocation equations take the form
\begin{equation}\label{eq:lv-fund}
\Big[\bar{\mathbf{X}}\bar{\mathbf{T}}-\bar{\mathbf{D}}\bar{\mathbf{Z}}\Big]\mathbf{A}
-\bar{\mathbf{C}}\Big(\lambda_2\mathbf{Z}\mathbf{A}_1+\lambda_1\mathbf{Z}\mathbf{A}_2+\diag(\mathbf{Z}\mathbf{A}_1)\,\mathbf{Z}\mathbf{A}_2\Big)
=\bar{\mathbf{D}}\bar{\lambda}+\lambda_1\lambda_2\bar{\mathbf{C}}\one.
\end{equation}
After the system is solved, the approximate solutions are
\begin{equation}\label{eq:sol-two}
\rho_{i,N}(\kp)=\lambda_i+\kp\,\mathbf{X}(\kp)\mathbf{H}\mathbf{T}\mathbf{A}_i,\qquad i=1,2.
\end{equation}

\subsection{Solution of the nonlinear system}\label{subsec:newton}

The algebraic systems \eqref{eq:fund}, \eqref{eq:rm-colloc} and \eqref{eq:lv-fund} are solved by Newton's method. For \eqref{eq:fund}, the Jacobian is available in closed form,
\[
\mathbf{J}(\mathbf{A})=\mathbf{X}\mathbf{T}-r\mathbf{Z}+\frac{2r\lambda}{K}\mathbf{Z}+\frac{2r}{K}\diag(\mathbf{Z}\mathbf{A})\,\mathbf{Z},
\]
and the Jacobians of the two-species systems are obtained in the same way. For a single parameter value, $\mathbf{A}=\mathbf{0}$ (that is, the constant initial state) is used as the initial guess. In a parameter study, the coefficient vector computed at the preceding parameter value is used as the initial guess for the next one. The matrices $\mathbf{X}$, $\mathbf{T}$, $\mathbf{H}$ and $\mathbf{Z}$ are independent of the parameters (Remark~\ref{rem:integral}) and are computed only once. The residual and the Jacobian depend on $\mathbf{A}$ and are re-evaluated at every Newton iteration. For \eqref{eq:fund}, the harvesting rate $H$ enters only $\mathbf{G}$, so $\mathbf{J}(\mathbf{A})$ has the same form for all $H$. For \eqref{eq:rm-colloc}, $K$ and $h$ also enter the Jacobian.

\section{Residual error estimation}\label{sec:error}

In this section, we present a residual-based error estimation procedure. The approximate solution is substituted into the original model to obtain a residual function, which is then used to derive an equation for the approximation error. This error equation is subsequently solved using the proposed collocation method.

For a model $\boldsymbol{\rho}'=\mathbf{F}(\boldsymbol{\rho})$ with approximate solution $\boldsymbol{\rho}_N$, the residual is $\mathbf{R}_N(\kp)=\boldsymbol{\rho}_N'(\kp)-\mathbf{F}(\boldsymbol{\rho}_N(\kp))$, and the error $\mathbf{e}_N=\boldsymbol{\rho}-\boldsymbol{\rho}_N$ satisfies
\begin{equation}\label{eq:err-general}
\mathbf{e}_N'(\kp)=\mathbf{F}\big(\boldsymbol{\rho}_N(\kp)+\mathbf{e}_N(\kp)\big)-\mathbf{F}\big(\boldsymbol{\rho}_N(\kp)\big)-\mathbf{R}_N(\kp),\qquad \mathbf{e}_N(0)=\mathbf{0}.
\end{equation}
The error satisfies the homogeneous initial condition $e_N(0)=0$, since $\rho_N$ satisfies the original initial condition exactly. Solving \eqref{eq:err-general} by the method of Section~\ref{sec:method} with $M>N$ gives the estimated error $\mathbf{e}_{N,M}$ and the corrected solution $\boldsymbol{\rho}_{N,M}=\boldsymbol{\rho}_N+\mathbf{e}_{N,M}$.

\subsection{Single species model}

For \eqref{eq:harv}, the residual function is
\begin{equation}\label{eq:res1}
R_N(\kp)=\rho_N'(\kp)-r\rho_N(\kp)\Big(1-\frac{\rho_N(\kp)}{K}\Big)+H.
\end{equation}
Since $\rho(\kp)=\rho_N(\kp)+e_N(\kp)$ satisfies \eqref{eq:harv} exactly, subtracting \eqref{eq:res1} from \eqref{eq:harv} gives
\begin{equation}\label{eq:err1}
e_N'(\kp)=re_N(\kp)-\frac{r}{K}\Big(e_N(\kp)^2+2e_N(\kp)\rho_N(\kp)\Big)-R_N(\kp),\qquad e_N(0)=0.
\end{equation}
The harvesting term cancels, so \eqref{eq:err1} has the same form for all $H$.

\subsection{Interacting species model}

For \eqref{eq:lv}, the residual functions are
\begin{equation}\label{eq:res2}
\begin{aligned}
R_{1,N}(\kp)&=\rho_{1,N}'(\kp)-a\rho_{1,N}(\kp)+b\rho_{1,N}(\kp)\rho_{2,N}(\kp),\\
R_{2,N}(\kp)&=\rho_{2,N}'(\kp)+d\rho_{2,N}(\kp)-c\rho_{1,N}(\kp)\rho_{2,N}(\kp).
\end{aligned}
\end{equation}
With $e_{i,N}=\rho_i-\rho_{i,N}$ and
\[
\rho_1\rho_2-\rho_{1,N}\rho_{2,N}=e_{1,N}e_{2,N}+e_{2,N}\rho_{1,N}+e_{1,N}\rho_{2,N},
\]
the error system becomes
\begin{equation}\label{eq:err2}
\begin{aligned}
e_{1,N}'(\kp)&=ae_{1,N}(\kp)-b\big[e_{1,N}e_{2,N}+e_{2,N}\rho_{1,N}+e_{1,N}\rho_{2,N}\big](\kp)-R_{1,N}(\kp),\\
e_{2,N}'(\kp)&=-de_{2,N}(\kp)+c\big[e_{1,N}e_{2,N}+e_{2,N}\rho_{1,N}+e_{1,N}\rho_{2,N}\big](\kp)-R_{2,N}(\kp),
\end{aligned}
\end{equation}
with $e_{1,N}(0)=e_{2,N}(0)=0$. Solving \eqref{eq:err2} by the proposed method gives $e_{1,N,M}(\kp)$ and $e_{2,N,M}(\kp)$.
The resulting correction may also be interpreted
as a degree-refinement procedure, since the
corrected approximation satisfies the original
collocation equations at the higher degree $M$.

\subsection{A posteriori error bound on a finite interval}\label{subsec:bound}

The error equation \eqref{eq:err-general} also gives a rigorous bound on the error in terms of the residual, which can be computed from the approximate solution alone. To make the dependence on the bifurcation parameter explicit, we write the model as $\boldsymbol{\rho}'=\mathbf{F}(\boldsymbol{\rho};\mu)$ and its residual as $\mathbf{R}_N(\kp)=\boldsymbol{\rho}_N'(\kp)-\mathbf{F}(\boldsymbol{\rho}_N(\kp);\mu)$, and we denote by $\|\cdot\|$ a fixed vector norm.

\begin{theorem}\label{thm:bound}
Let $T>0$, let $\Lambda$ be a compact set of parameter values, and for $\mu\in\Lambda$ consider
\[
\boldsymbol{\rho}'(\kp)=\mathbf{F}(\boldsymbol{\rho}(\kp);\mu),\qquad \boldsymbol{\rho}(0)=\boldsymbol{\lambda},\qquad 0\le\kp\le T.
\]
Assume that the exact solution $\boldsymbol{\rho}$ exists on $[0,T]$, and let $\boldsymbol{\rho}_N$ be the approximate solution of Section~\ref{sec:method}, so that $\boldsymbol{\rho}_N(0)=\boldsymbol{\lambda}$. Let $\Omega$ be a set containing the exact and approximate trajectories for every $\mu\in\Lambda$ and every $\kappa\in[0,T]$, and assume that there exists a constant $L>0$, independent of $\mu\in\Lambda$, such that
\[
\|\mathbf{F}(\mathbf{v};\mu)-\mathbf{F}(\mathbf{w};\mu)\|\le L\|\mathbf{v}-\mathbf{w}\|\qquad\text{for all }\mathbf{v},\mathbf{w}\in\Omega,\ \mu\in\Lambda.
\]
Then, for all $\kp\in[0,T]$,
\begin{equation}\label{eq:bound-pointwise}
\|\boldsymbol{\rho}(\kp)-\boldsymbol{\rho}_N(\kp)\|\le\int_0^{\kp}e^{L(\kp-s)}\|\mathbf{R}_N(s)\|\,ds,
\end{equation}
and consequently
\begin{equation}\label{eq:bound}
\max_{0\le\kp\le T}\|\boldsymbol{\rho}(\kp)-\boldsymbol{\rho}_N(\kp)\|\le\frac{e^{LT}-1}{L}\,\max_{0\le\kp\le T}\|\mathbf{R}_N(\kp)\|.
\end{equation}
\end{theorem}

\begin{proof}
Let $\mathbf{e}_N=\boldsymbol{\rho}-\boldsymbol{\rho}_N$. Since the initial condition is built into the approximation, $\mathbf{e}_N(0)=\mathbf{0}$, and integrating \eqref{eq:err-general} from $0$ to $\kp$ gives
\[
\mathbf{e}_N(\kp)=\int_0^{\kp}\Big[\mathbf{F}(\boldsymbol{\rho}(s);\mu)-\mathbf{F}(\boldsymbol{\rho}_N(s);\mu)\Big]ds-\int_0^{\kp}\mathbf{R}_N(s)\,ds.
\]
By the Lipschitz condition, $\varphi(\kp):=\|\mathbf{e}_N(\kp)\|$ satisfies
\[
\varphi(\kp)\le m(\kp):=L\int_0^{\kp}\varphi(s)\,ds+\int_0^{\kp}\|\mathbf{R}_N(s)\|\,ds .
\]
The function $m$ is continuously differentiable, $m(0)=0$ and $m'(\kp)=L\varphi(\kp)+\|\mathbf{R}_N(\kp)\|\le Lm(\kp)+\|\mathbf{R}_N(\kp)\|$. Hence $\big(e^{-L\kp}m(\kp)\big)'\le e^{-L\kp}\|\mathbf{R}_N(\kp)\|$, and integration from $0$ to $\kp$ gives $m(\kp)\le\int_0^{\kp}e^{L(\kp-s)}\|\mathbf{R}_N(s)\|\,ds$. Since $\varphi\le m$, this proves \eqref{eq:bound-pointwise}. Bounding $\|\mathbf{R}_N(s)\|$ by its maximum on $[0,T]$ and using $\int_0^{\kp}e^{L(\kp-s)}ds=(e^{L\kp}-1)/L\le(e^{LT}-1)/L$ gives \eqref{eq:bound}.
\end{proof}

\begin{remark}\label{rem:bound}
The right-hand side of \eqref{eq:bound} involves only the residual of the computed solution and the constant $L$, so it is an a posteriori bound. Under the uniform Lipschitz assumption of Theorem~\ref{thm:bound}, the bound remains valid as $\mu$ crosses a bifurcation value in $\Lambda$. In particular, the estimate does not require the equilibria to remain hyperbolic. On the other hand, the factor $(e^{LT}-1)/L$, which never exceeds $Te^{LT}$, grows exponentially with $T$; the bound is therefore informative on short intervals such as those of Sections~\ref{sec:results} and~\ref{sec:bif-results}, but not for the long-time behaviour discussed in Section~\ref{sec:longtime}.
\end{remark}

\section{Numerical validation against existing methods}\label{sec:results}

In this section, we validate the proposed integral collocation matrix method using the classical logistic and Lotka--Volterra population models. The numerical approximations are compared with results obtained using existing methods in the literature, and the accuracy of the proposed formulation is examined for different polynomial degrees.


\subsection{Single species: the logistic model}\label{subsec:res-logistic}

\begin{example}\label{ex:1}
Consider the logistic equation \cite{b11,b26,b22}
\begin{equation}\label{eq:ex1}
\begin{cases}
\dfrac{d\rho}{d\kp}=\rho(1-\rho), & 0\le\kp\le 1,\\[1.5ex]
\rho(0)=2,
\end{cases}
\end{equation}
that is, \eqref{eq:harv} with $r=K=1$, $\lambda=2$ and $H=0$. The exact solution is $\rho(\kp)=2/(2-e^{-\kp})$.
\end{example}

For $N=3$, the collocation points are $\kp_0=0$, $\kp_1=1/3$, $\kp_2=2/3$, $\kp_3=1$, and
\[
\mathbf{X}=\begin{bmatrix}
1 & 0 & 0 & 0\\
1 & 1/3 & (1/3)^2 & (1/3)^3\\
1 & 2/3 & (2/3)^2 & (2/3)^3\\
1 & 1 & 1 & 1
\end{bmatrix},\quad
\bar{\mathbf{X}}=\diag\Big(0,\frac13,\frac23,1\Big),
\]
\[
\mathbf{H}=\diag\Big(1,\frac12,\frac13,\frac14\Big),\quad
\mathbf{G}=-2\,\one,
\]
with $\mathbf{T}$ as in Section~\ref{subsec:boubaker}. Solving \eqref{eq:fund} gives the Boubaker coefficients
\[
\mathbf{A}=\begin{bmatrix}9.7128 & 2.6220 & -5.8564 & 2.4825\end{bmatrix}^T,
\]
and \eqref{eq:sol-single} gives the approximate solution
\[
\rho_3(\kp)=2-2\kp+2.5522\kp^2-1.9521\kp^3+0.6206\kp^4.
\]
Tables~\ref{tab:1}--\ref{tab:4} compare the absolute errors of the present method with those of other methods for different values of $N$.

\begin{table}[H]
\centering
\caption{Comparison of the absolute errors of \eqref{eq:ex1} for $N=3$.}\label{tab:1}
\begin{tabular}{ccccc}
\toprule
$\kp$ & Present & Pell--Lucas & Bessel & Adomian D.\\
 & Method & Method \cite{b23} & Method \cite{b18} & Method \cite{b27}\\
\midrule
0.0 & 0          & 1.0593e-06 & 0          & 0\\
0.2 & 5.6292e-03 & 9.8854e-03 & 9.8863e-03 & 7.7608e-03\\
0.4 & 4.8137e-03 & 8.6300e-03 & 8.6310e-03 & 1.0145e-01\\
0.6 & 6.0687e-04 & 2.6572e-03 & 2.6560e-03 & 4.3418e-01\\
0.8 & 1.6225e-03 & 6.5266e-03 & 6.5282e-03 & 1.1884e+00\\
1.0 & 4.6791e-03 & 7.8721e-02 & 7.8723e-02 & 2.5587e+00\\
\bottomrule
\end{tabular}
\end{table}

\begin{table}[H]
\centering
\caption{Comparison of the absolute errors of \eqref{eq:ex1} for $N=5$.}\label{tab:2}
\begin{tabular}{ccccc}
\toprule
$\kp$ & Present & Pell--Lucas & Galerkin & Adomian D.\\
 & Method & Method \cite{b23} & Method \cite{b22} & Method \cite{b27}\\
\midrule
0.0 & 0          & 4.6502e-08 & 0          & 0\\
0.2 & 3.6174e-04 & 6.2170e-04 & 3.1731e-04 & 6.4611e-04\\
0.4 & 1.3338e-04 & 1.7693e-04 & 2.4464e-04 & 3.3785e-02\\
0.6 & 1.5462e-04 & 3.2242e-04 & 5.3748e-05 & 3.2532e-01\\
0.8 & 3.0473e-05 & 2.1499e-04 & 2.3628e-04 & 1.5830e+00\\
1.0 & 2.5614e-04 & 7.2039e-03 & 4.7008e-08 & 5.3254e+00\\
\bottomrule
\end{tabular}
\end{table}

\begin{table}[H]
\centering
\caption{Comparison of the absolute errors of \eqref{eq:ex1} for $N=6$.}\label{tab:3}
\begin{tabular}{ccccc}
\toprule
$\kp$ & Present & Galerkin & Bessel & Homotopy P.\\
 & Method & Method \cite{b22} & Method \cite{b18} & Method \cite{b26}\\
\midrule
0.0 & 0          & 0          & 0          & 0\\
0.2 & 8.5586e-05 & 4.5167e-05 & 1.4442e-04 & 1.8643e-04\\
0.4 & 4.3135e-05 & 6.0264e-05 & 6.9504e-05 & 1.9497e-02\\
0.6 & 2.8750e-05 & 6.9106e-05 & 3.9746e-05 & 2.8160e-01\\
0.8 & 3.2361e-05 & 5.6255e-05 & 1.1093e-04 & 1.8270e+00\\
1.0 & 3.3512e-05 & 5.7646e-10 & 2.2060e-03 & 7.6876e+00\\
\bottomrule
\end{tabular}
\end{table}

\begin{table}[H]
\centering
\small
\caption{Comparison of the absolute errors of \eqref{eq:ex1} for $N=8,10$.}\label{tab:4}
\setlength{\tabcolsep}{4pt}
\begin{tabular}{ccccccc}
\toprule
 & Present & Galerkin & Adomian D. & Homotopy P. & Present & Galerkin\\
 & Method & Method \cite{b22} & Method \cite{b27} & Method \cite{b26} & Method & Method \cite{b22}\\
$\kp$ & $N=8$ & $N=8$ & $N=8$ & $N=8$ & $N=10$ & $N=10$\\
\midrule
0.0 & 0          & 0          & 0          & 0          & 0          & 0\\
0.2 & 5.2088e-06 & 2.9698e-06 & 1.5521e-04 & 1.5521e-05 & 4.0333e-07 & 1.0794e-05\\
0.4 & 3.5029e-06 & 3.7031e-06 & 6.4928e-03 & 6.4928e-03 & 2.6904e-07 & 1.8150e-05\\
0.6 & 2.4340e-06 & 2.8054e-06 & 2.1100e-01 & 2.1100e-01 & 1.8434e-07 & 1.7900e-05\\
0.8 & 1.6810e-06 & 1.8500e-06 & 2.4338e+00 & 2.4338e+00 & 1.2313e-07 & 1.4082e-05\\
1.0 & 2.4946e-06 & 6.0696e-11 & 1.5991e+00 & 1.5991e+00 & 2.0091e-07 & 3.2620e-10\\
\bottomrule
\end{tabular}
\end{table}

\begin{figure}[H]
\centering
\begin{minipage}{0.48\textwidth}
\centering
\includegraphics[width=\linewidth]{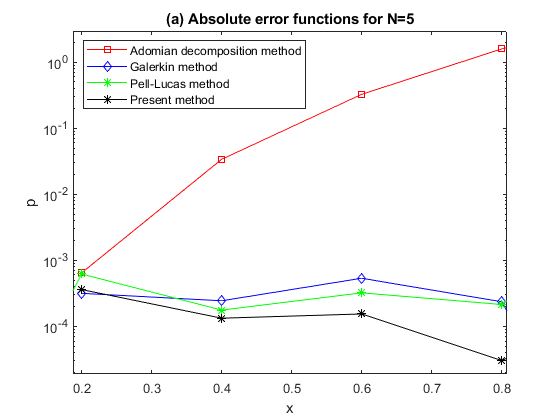}
\caption{Absolute error functions of \eqref{eq:ex1} for $N=5$.}\label{fig:1}
\end{minipage}\hfill
\begin{minipage}{0.48\textwidth}
\centering
\includegraphics[width=\linewidth]{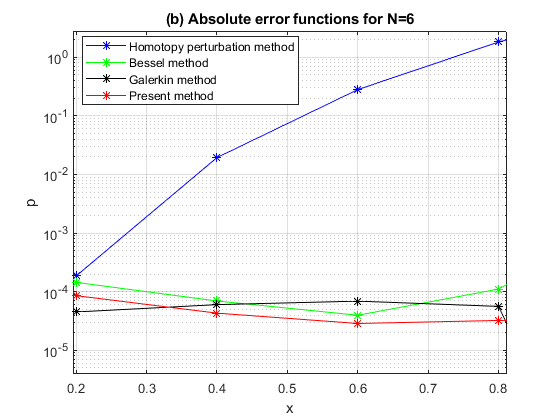}
\caption{Absolute error functions of \eqref{eq:ex1} for $N=6$.}\label{fig:2}
\end{minipage}
\end{figure}

Table~\ref{tab:1} compares the errors for $N=3$ with the Pell--Lucas method \cite{b23}, the Bessel method \cite{b18} and the Adomian decomposition method \cite{b27}. For $N=5$ and $N=6$, comparisons with further methods are given in Tables~\ref{tab:2} and \ref{tab:3} \cite{b26,b22}, and Table~\ref{tab:4} considers $N=8$ and $N=10$. The present method is more accurate than the Pell--Lucas, Bessel, Adomian decomposition and homotopy perturbation methods at all interior points, and comparable to the Galerkin method for $N=5,6,8$; for $N=10$ it is more accurate than the Galerkin method at all interior points. For a given $N$, the proposed method solves a system of
$N+1$ nonlinear algebraic equations for $N+1$ unknown
coefficients. Because the initial condition is built
into the integral representation rather than imposed
through one of these equations, the present method
yields a polynomial approximation of degree at most
$N+1$. Figures~\ref{fig:1} and \ref{fig:2} show the comparisons for $N=5$ and $N=6$.

\begin{figure}[H]
\centering
\begin{minipage}{0.48\textwidth}
\centering
\includegraphics[width=\linewidth]{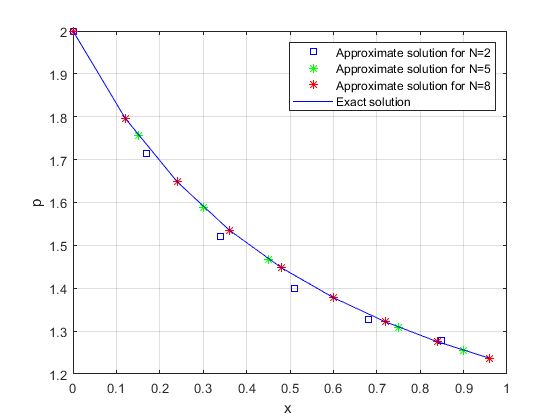}
\caption{Approximate solutions and exact solution of Example~\ref{ex:1}.}\label{fig:3}
\end{minipage}\hfill
\begin{minipage}{0.48\textwidth}
\centering
\includegraphics[width=\linewidth]{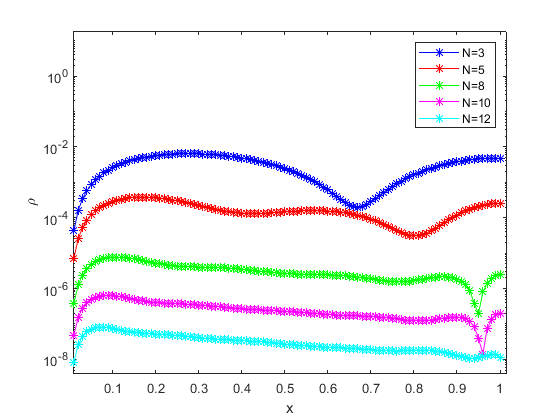}
\caption{Absolute error functions of Example~\ref{ex:1} for different values of $N$.}\label{fig:4}
\end{minipage}
\end{figure}

Figure~\ref{fig:3} compares the exact solution with the approximate solutions for different values of $N$. Even for $N=2$ the solution is approximated well, and the approximation improves as $N$ increases. This is seen more clearly in Figure~\ref{fig:4}, which shows the absolute error functions for $N=3,5,8,10,12$: the error decreases rapidly with $N$.

The error estimation of Section~\ref{sec:error} is assessed in Table~\ref{tab:5}, where the estimated errors $e_{N,M}(\kp)$ obtained from \eqref{eq:err1} are compared with the actual errors $e_N(\kp)$. The estimated errors are
generally of the same order of magnitude
as the actual errors at the reported
nonzero time points, suggesting that
the residual-based correction provides
a useful indication of the approximation
error in this example. The corrected solution
$\rho_{N,M}=\rho_N+e_{N,M}$ may also be
used to improve the approximation.

\begin{table}[H]
\centering
\caption{Comparison of actual and estimated errors of \eqref{eq:ex1}.}\label{tab:5}
\begin{tabular}{ccccc}
\toprule
 & Actual errors & Estimated errors & Actual errors & Estimated errors\\
$\kp$ & $N=3$ & $N=3,\ M=4$ & $N=8$ & $N=8,\ M=9$\\
 & $e_3(\kp)$ & $e_{3,4}(\kp)$ & $e_8(\kp)$ & $e_{8,9}(\kp)$\\
\midrule
0.0 & 0          & 0          & 0          & 0\\
0.2 & 5.6292e-03 & 4.1475e-03 & 5.2088e-06 & 3.7975e-06\\
0.4 & 4.8137e-03 & 4.1892e-03 & 3.5029e-06 & 2.5558e-06\\
0.6 & 6.0687e-04 & 1.5356e-04 & 2.4340e-06 & 1.7756e-06\\
0.8 & 1.6225e-03 & 1.0756e-03 & 1.6810e-06 & 1.1760e-06\\
1.0 & 4.6791e-03 & 5.2046e-03 & 2.4946e-06 & 3.8915e-06\\
\bottomrule
\end{tabular}
\end{table}

\subsection{Interacting species: the Lotka--Volterra model}\label{subsec:res-lv}

\begin{example}\label{ex:2}
Consider the predator--prey model \cite{b23}
\begin{equation}\label{eq:ex2}
\begin{cases}
\dfrac{d\rho_1}{d\kp}=\rho_1(1-\rho_2),\\[1.5ex]
\dfrac{d\rho_2}{d\kp}=\rho_2(\rho_1-1),\\[1.5ex]
\rho_1(0)=1.3,\quad \rho_2(0)=0.6,
\end{cases}
\end{equation}
that is, \eqref{eq:lv} with $a=b=c=d=1$, $\lambda_1=1.3$ and $\lambda_2=0.6$.
\end{example}

The solutions of \eqref{eq:ex2} lie on the closed curves
\begin{equation}\label{eq:invariant}
V=\rho_1-\ln(\rho_1)+\rho_2-\ln(\rho_2),
\end{equation}
where $V$ is constant along each orbit and is determined by the initial conditions. For $N=3$, solving \eqref{eq:lv-fund} and using \eqref{eq:sol-two} gives
\begin{align*}
\rho_{1,3}(\kp)&=1.3+0.52\kp+0.0039\kp^2-0.1607\kp^3-0.0142\kp^4,\\
\rho_{2,3}(\kp)&=0.6+0.18\kp+0.1687\kp^2+0.0960\kp^3-0.0380\kp^4.
\end{align*}
Table~\ref{tab:6} compares the approximate values for $N=3$ with those of three other methods.

\begin{table}[H]
\centering
\small
\caption{Comparison of approximate solution values of \eqref{eq:ex2} for $N=3$.}\label{tab:6}
\begin{tabular}{ccccc}
\toprule
$\kp$ & Present & Bessel \cite{b18} & Pell--Lucas \cite{b23} & Adomian D. \cite{b27}\\
\midrule
 & $\rho_1(\kp)$ & $\rho_1(\kp)$ & $\rho_1(\kp)$ & $\rho_1(\kp)$\\
0.0 & 1.3000000000000 & 1.30000000000 & 1.3000000000000 & 1.30000000000\\
0.2 & 1.4028489763086 & 1.40290178389 & 1.4026394819748 & 1.40258240000\\
0.4 & 1.4979814215300 & 1.49792366380 & 1.4991034348623 & 1.49873920000\\
0.6 & 1.5768656435611 & 1.57654043213 & 1.5797624010661 & 1.58308480000\\
0.8 & 1.6304233282356 & 1.63022688123 & 1.6349869229895 & 1.65023360000\\
1.0 & 1.6490295393248 & 1.65045780349 & 1.6551475430361 & 1.69480000000\\
\midrule
 & $\rho_2(\kp)$ & $\rho_2(\kp)$ & $\rho_2(\kp)$ & $\rho_2(\kp)$\\
0.0 & 0.6000000000000 & 0.600000000000 & 0.6000000000000 & 0.600000000000\\
0.2 & 0.6434561516213 & 0.643816473668 & 0.6391655213222 & 0.643695200000\\
0.4 & 0.7041673569717 & 0.704679548890 & 0.6990959089914 & 0.704281600000\\
0.6 & 0.7845522607164 & 0.784709706990 & 0.7796190936649 & 0.784010400000\\
0.8 & 0.8855688661009 & 0.886027429292 & 0.8805630060003 & 0.885132800000\\
1.0 & 1.0067145349511 & 1.010753197120 & 1.0017555766551 & 1.009900000000\\
\bottomrule
\end{tabular}
\end{table}

\begin{figure}[H]
\centering
\begin{minipage}{0.48\textwidth}
\centering
\includegraphics[width=\linewidth]{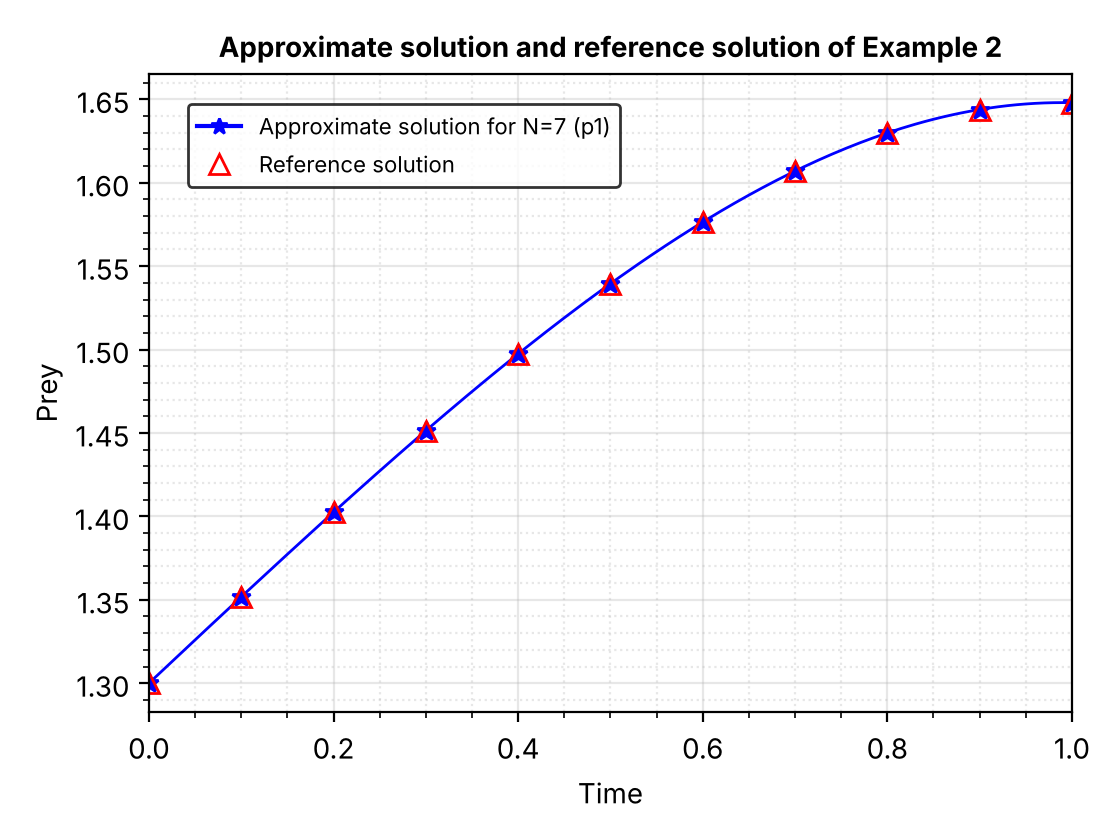}
\caption{Approximate ($N=7$) and reference prey solution $\rho_1$ of \eqref{eq:ex2}.}\label{fig:5}
\end{minipage}\hfill
\begin{minipage}{0.48\textwidth}
\centering
\includegraphics[width=\linewidth]{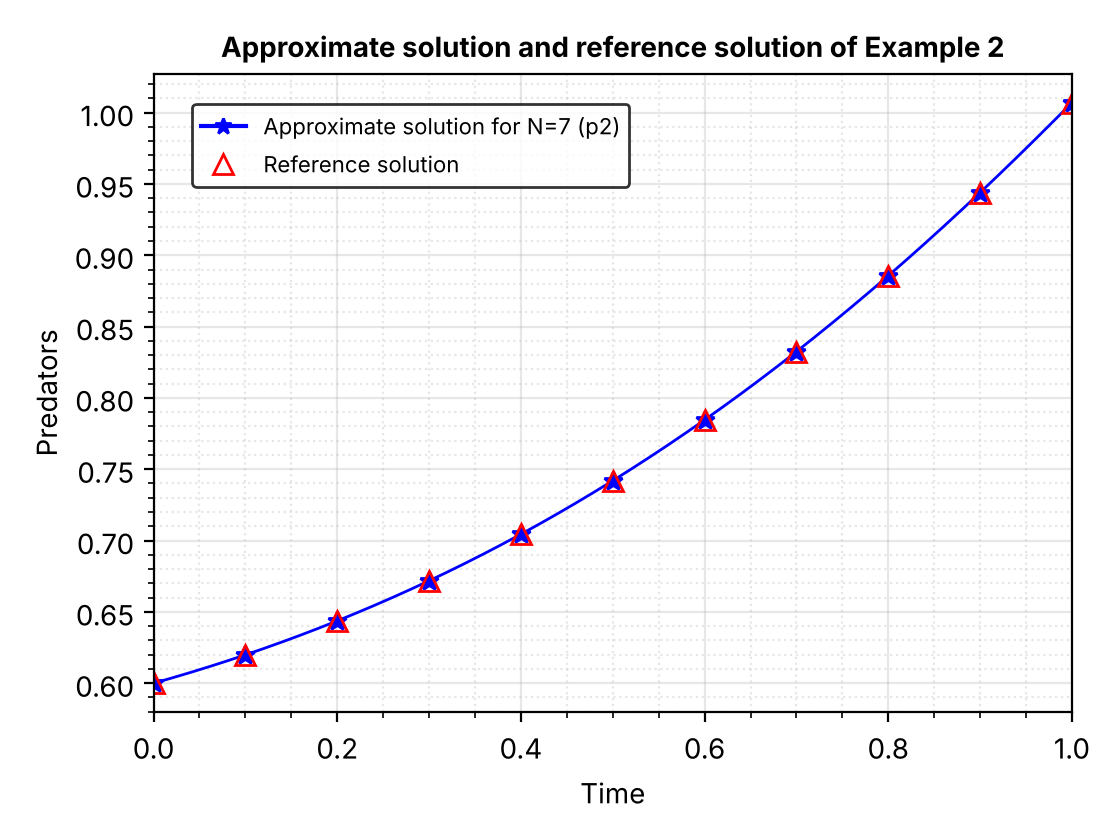}
\caption{Approximate ($N=7$) and reference predator solution $\rho_2$ of \eqref{eq:ex2}.}\label{fig:6}
\end{minipage}
\end{figure}

\begin{figure}[H]
\centering
\begin{minipage}{0.48\textwidth}
\centering
\includegraphics[width=\linewidth]{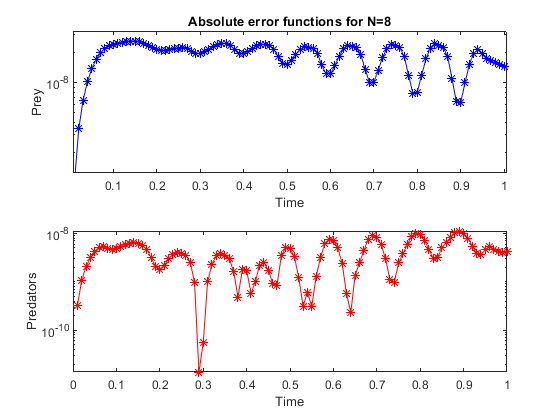}
\caption{Absolute error functions of \eqref{eq:ex2} for $N=8$.}\label{fig:7}
\end{minipage}\hfill
\begin{minipage}{0.48\textwidth}
\centering
\includegraphics[width=\linewidth]{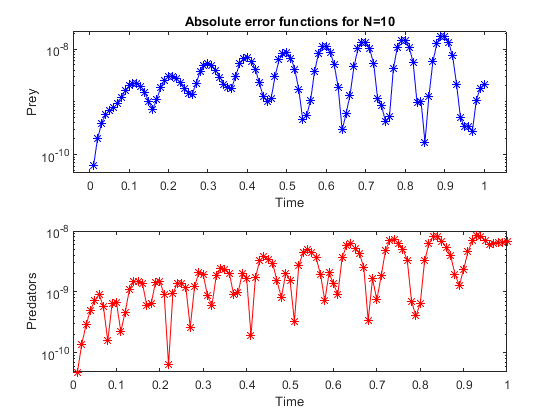}
\caption{Absolute error functions of \eqref{eq:ex2} for $N=10$.}\label{fig:8}
\end{minipage}
\end{figure}

Since \eqref{eq:ex2} has no closed-form solution, the errors for this example are computed against a reference solution obtained by an adaptive Runge--Kutta method (MATLAB's \texttt{ode45}) with relative tolerance $10^{-13}$ and absolute tolerance $10^{-14}$. Figures~\ref{fig:5} and \ref{fig:6} compare the approximate solutions for $N=7$ with the reference solution; the two are graphically indistinguishable. The absolute errors are shown for $N=8$ and $N=10$ in Figures~\ref{fig:7} and \ref{fig:8}; they are of order $10^{-8}$ and $10^{-9}$, respectively.

\begin{figure}[H]
\centering
\begin{minipage}{0.48\textwidth}
\centering
\includegraphics[width=\linewidth]{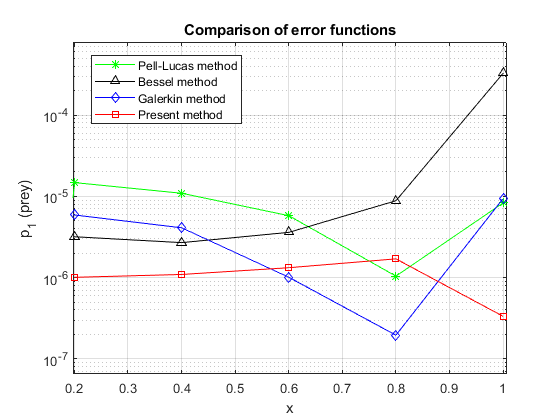}
\caption{Comparison of the error functions of the prey $\rho_1$ of \eqref{eq:ex2} for $N=6$.}\label{fig:9}
\end{minipage}\hfill
\begin{minipage}{0.48\textwidth}
\centering
\includegraphics[width=\linewidth]{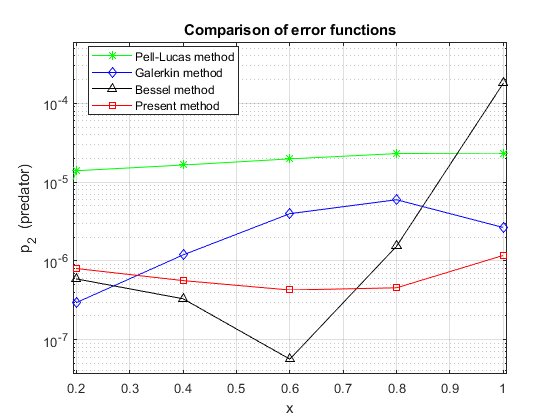}
\caption{Comparison of the error functions of the predator $\rho_2$ of \eqref{eq:ex2} for $N=6$.}\label{fig:10}
\end{minipage}
\end{figure}

The approximate values in Table~\ref{tab:6} do not, by themselves, establish the accuracy of the different methods. Therefore, Tables~\ref{tab:7} and \ref{tab:8} compare the absolute errors for $N=3$ and $N=6$, respectively. For both the prey and the predator, the present method generally produces errors that are smaller than or comparable to those of the other methods. In contrast, the errors of some competing methods, including the Bessel, Adomian decomposition and homotopy perturbation methods increase considerably towards $\kp=1$. Figures~\ref{fig:9} and \ref{fig:10} show these comparisons for $N=6$.

\begin{table}[H]
\centering
\small
\caption{Comparison of the absolute errors of \eqref{eq:ex2} for $N=3$.}\label{tab:7}
\setlength{\tabcolsep}{4pt}
\begin{tabular}{ccccccc}
\toprule
$\kp$ & Present & Galerkin & Pell--Lucas & Bessel & Adomian D. & Homotopy P.\\
 & Method & Method \cite{b22} & Method \cite{b23} & Method \cite{b18} & Method \cite{b27} & Method \cite{b26}\\
\midrule
\multicolumn{7}{l}{Prey}\\
0.0 & 0          & 4.7000e-03 & 0          & 0          & 0          & 0\\
0.2 & 3.4817e-04 & 1.8000e-03 & 2.3090e-03 & 2.2000e-03 & 1.5892e-04 & 1.5892e-04\\
0.4 & 5.5984e-04 & 4.6228e-04 & 4.2404e-03 & 1.1000e-03 & 1.2500e-02 & 1.2500e-02\\
0.6 & 4.0869e-04 & 1.3000e-03 & 6.2151e-03 & 1.5000e-03 & 4.1200e-02 & 4.1200e-02\\
0.8 & 5.3714e-04 & 2.7080e-04 & 8.2833e-03 & 6.0000e-03 & 9.4200e-02 & 9.4200e-02\\
1.0 & 1.0315e-03 & 8.7994e-04 & 1.0125e-02 & 2.1000e-02 & 1.7410e-01 & 1.7410e-01\\
\midrule
\multicolumn{7}{l}{Predator}\\
0.0 & 0          & 6.0000e-03 & 8.6736e-19 & 0          & 0          & 0\\
0.2 & 2.5291e-04 & 2.0000e-03 & 5.7230e-03 & 5.3700e-04 & 3.1236e-04 & 3.1236e-04\\
0.4 & 2.9089e-04 & 2.5000e-03 & 6.2559e-03 & 4.1061e-04 & 2.3000e-03 & 2.3000e-03\\
0.6 & 3.6613e-05 & 1.6000e-03 & 5.5295e-03 & 8.1424e-04 & 6.8000e-03 & 6.8000e-03\\
0.8 & 6.6267e-05 & 3.6000e-03 & 5.2014e-03 & 4.9000e-03 & 1.2600e-02 & 1.2600e-02\\
1.0 & 3.0924e-04 & 9.8000e-03 & 4.6559e-03 & 2.8200e-02 & 1.4900e-02 & 1.4900e-02\\
\bottomrule
\end{tabular}
\end{table}

\begin{table}[H]
\centering
\caption{Comparison of the absolute errors of \eqref{eq:ex2} for $N=6$.}\label{tab:8}
\begin{tabular}{ccccc}
\toprule
$\kp$ & Present & Galerkin & Pell--Lucas & Bessel\\
 & Method & Method \cite{b22} & Method \cite{b23} & Method \cite{b18}\\
\midrule
\multicolumn{5}{l}{Prey}\\
0.0 & 0          & 2.6784e-05 & 3.1171e-19 & 0\\
0.2 & 1.0080e-06 & 5.9021e-06 & 1.4774e-05 & 3.1839e-06\\
0.4 & 1.0936e-06 & 4.1061e-06 & 1.0934e-05 & 2.6961e-06\\
0.6 & 1.3243e-06 & 1.0099e-06 & 5.7883e-06 & 3.6045e-06\\
0.8 & 1.7029e-06 & 1.9543e-07 & 1.0427e-06 & 8.8329e-06\\
1.0 & 3.3877e-07 & 9.3932e-06 & 8.3011e-06 & 3.2721e-04\\
\midrule
\multicolumn{5}{l}{Predator}\\
0.0 & 0          & 9.0993e-06 & 2.3039e-19 & 0\\
0.2 & 8.0132e-07 & 2.9613e-07 & 1.3981e-05 & 5.9124e-07\\
0.4 & 5.6254e-07 & 1.1935e-06 & 1.6517e-05 & 3.3081e-07\\
0.6 & 4.2639e-07 & 3.9849e-06 & 1.9764e-05 & 5.6621e-08\\
0.8 & 4.5469e-07 & 5.9873e-06 & 2.3080e-05 & 1.5379e-06\\
1.0 & 1.1748e-06 & 2.6586e-06 & 2.3434e-05 & 1.8044e-04\\
\bottomrule
\end{tabular}
\end{table}

\section{Numerical results across the bifurcations}\label{sec:bif-results}

In this section, the method is applied to the families \eqref{eq:harv} and \eqref{eq:rm} below, at, and beyond the bifurcation values established in Section~\ref{sec:models}.

\subsection{Single species across the saddle-node bifurcation}\label{subsec:res-sn}

We now vary the harvesting rate in \eqref{eq:harv} with the data of Example~\ref{ex:1} ($r=K=1$, $\lambda=2$), for which $H_{SN}=0.25$ by Proposition~\ref{prop:sn}. By Remark~\ref{rem:integral}, $H$ enters only the vector $\mathbf{G}$ in \eqref{eq:WG}, so the same matrices are used for all values of $H$. Table~\ref{tab:sn} reports the maximum absolute error on $[0,1]$ against the exact solution \eqref{eq:harv-exact} below ($H=0.20$), at ($H=0.25$) and beyond ($H=0.30$) the fold. The row $H=0$ corresponds to Example~\ref{ex:1}. The error decreases rapidly with increasing $N$ for all considered values of $H$. Moreover, the maximum error changes by less than a factor of $1.5$ between $H=0$ and $H=0.30$, indicating that the method maintains comparable short-time accuracy below, at, and beyond the saddle-node bifurcation. These experiments are restricted to $[0,1]$; the longer time intervals required to observe critical slowing down and extinction are considered in Section~\ref{sec:longtime}.

\begin{table}[H]
\centering
\caption{Maximum absolute error on $[0,1]$ for model \eqref{eq:harv}, $r=K=1$, $\lambda=2$ ($H_{SN}=0.25$).}\label{tab:sn}
\begin{tabular}{lcccc}
\toprule
$H$ & $N=3$ & $N=5$ & $N=8$ & $N=10$\\
\midrule
$0$ (Example~\ref{ex:1}) & 6.3837e-03 & 3.7594e-04 & 7.7132e-06 & 6.3717e-07\\
$0.20$ & 7.3876e-03 & 4.4977e-04 & 9.7477e-06 & 8.3614e-07\\
$0.25$ (fold) & 7.6491e-03 & 4.6931e-04 & 1.0303e-05 & 8.9165e-07\\
$0.30$ & 7.9150e-03 & 4.8928e-04 & 1.0877e-05 & 9.4957e-07\\
\bottomrule
\end{tabular}
\end{table}

\subsection{Interacting species across the Hopf bifurcation}\label{subsec:res-hopf}

We now apply the method to the Rosenzweig--MacArthur model \eqref{eq:rm} with the parameters of Example~\ref{ex:2} ($a=b=c=d=1$, $\lambda_1=1.3$, $\lambda_2=0.6$) and $h=1/2$, for which $K_T=2$ and $K_H=6$ by Proposition~\ref{prop:hopf}. The collocation system \eqref{eq:rm-colloc} is solved for $K=4$ (stable focus), $K=6$ (Hopf point) and $K=8$ (limit cycle); again the matrices $\mathbf{X}$, $\mathbf{T}$, $\mathbf{H}$ and $\mathbf{Z}$ are the same for all values of $K$. Table~\ref{tab:hopf} reports the maximum error on $[0,1]$ against a reference solution computed by an adaptive Runge--Kutta method with tolerance $10^{-13}$. The results indicate that the method maintains comparable short-time accuracy across the Hopf bifurcation threshold. For each $N$, the maximum errors at the three parameter values differ by at most a factor of approximately $6.5$. Moreover, the errors decrease rapidly with increasing $N$, reaching values of order $10^{-13}$ for $N=10$ in all three regimes.

\begin{table}[H]
\centering
\caption{Maximum absolute error $\max_{i}\max_{\kp\in[0,1]}|\rho_i-\rho_{i,N}|$ for model \eqref{eq:rm}, $a=b=c=d=1$, $h=1/2$ ($K_H=6$).}\label{tab:hopf}
\begin{tabular}{lcccc}
\toprule
$K$ & $N=3$ & $N=5$ & $N=8$ & $N=10$\\
\midrule
$4$ (stable focus) & 1.1572e-05 & 4.1540e-08 & 2.1034e-11 & 1.5210e-13\\
$6$ (Hopf point) & 1.4249e-05 & 1.4580e-07 & 1.5437e-11 & 2.7067e-13\\
$8$ (limit cycle) & 5.0457e-05 & 2.6589e-07 & 7.0482e-11 & 3.8103e-13\\
\bottomrule
\end{tabular}
\end{table}

\subsection{Parameter sweeps}\label{subsec:sweep}

Finally, we examine the computational efficiency of Newton's method during parameter sweeps. The harvesting rate is varied over $61$ equally spaced values in $[0,0.3]$, which crosses $H_{SN}=0.25$, and the carrying capacity over $81$ equally spaced values in $[4,8]$, which crosses $K_H=6$; all other data are as above. For each $N$, the matrices $\mathbf{X}$, $\mathbf{T}$, $\mathbf{H}$ and $\mathbf{Z}$ are constructed once and reused for all parameter values (Remark~\ref{rem:integral}). Each collocation system is solved twice: with the constant initial state $\mathbf{A}=\mathbf{0}$ as the initial guess, and with the solution at the preceding parameter value as the initial guess (Section~\ref{subsec:newton}). Table~\ref{tab:sweep} reports the mean number of Newton steps per parameter value. Using the solution at the preceding parameter value as the initial guess reduces the average number of Newton iterations by approximately $25$--$40\%$ in the considered experiments. Furthermore, the numerical solutions obtained using the two initialization strategies agree to within $10^{-12}$ on $[0,1]$.

\begin{table}[H]
\centering
\caption{Mean number of Newton steps per parameter value in the parameter sweeps.}\label{tab:sweep}
\begin{tabular}{llcc}
\toprule
Sweep & $N$ & $\mathbf{A}=\mathbf{0}$ & preceding solution\\
\midrule
model \eqref{eq:harv}, $H\in[0,0.3]$ & 5  & 5.00 & 3.03\\
                                      & 10 & 8.57 & 6.26\\
model \eqref{eq:rm}, $K\in[4,8]$      & 5  & 4.00 & 2.46\\
                                      & 10 & 4.00 & 2.46\\
\bottomrule
\end{tabular}
\end{table}

\section{Long-time behaviour across the bifurcations}\label{sec:longtime}

The experiments of Section~\ref{sec:bif-results} are restricted to $[0,1]$. The qualitative effects of the bifurcations, namely extinction in finite time beyond $H_{SN}$, critical slowing down at $H_{SN}$ and $K_H$, and convergence to a limit cycle beyond $K_H$, appear on much longer time scales. On such intervals a single global polynomial is not adequate, and we use a piecewise version of the method.

Accurate long-time integration of nonlinear models presents additional numerical challenges, since errors may accumulate over extended intervals and short-time accuracy does not necessarily guarantee the correct reproduction of long-time dynamics. Numerical schemes specifically designed to capture long-time behaviour have therefore been developed, including methods for nonlinear models arising in geophysical fluid dynamics \cite{ColemanHanWang2025}.
Motivated by these challenges, we extend the proposed integral collocation method to a piecewise formulation, in which the time interval is divided into smaller subintervals and the collocation procedure is applied successively. This approach avoids constructing a single high-degree polynomial over a long time interval and enables the numerical investigation of long-time population dynamics.

\subsection{Piecewise formulation}\label{subsec:piecewise}

Let $\Delta>0$ and $\kp^{(j)}=j\Delta$, $j=0,1,\dots,J$, with $J\Delta=T$. On the $j$th subinterval $[\kp^{(j)},\kp^{(j+1)}]$ the solution is approximated as in \eqref{eq:int2},
\begin{equation}\label{eq:piecewise}
\boldsymbol{\rho}_N(\kp)=\boldsymbol{\lambda}^{(j)}+(\kp-\kp^{(j)})\,\mathbf{X}(\kp-\kp^{(j)})\mathbf{H}\mathbf{T}\mathbf{A}^{(j)},\qquad
\boldsymbol{\lambda}^{(j+1)}=\boldsymbol{\lambda}^{(j)}+\Delta\,\mathbf{X}(\Delta)\mathbf{H}\mathbf{T}\mathbf{A}^{(j)},
\end{equation}
with $\boldsymbol{\lambda}^{(0)}=\boldsymbol{\lambda}$, where $\mathbf{A}^{(j)}$ solves the collocation system of Section~\ref{sec:method} on $[0,\Delta]$ with initial value $\boldsymbol{\lambda}^{(j)}$. The integral formulation makes this extension straightforward. Since the initial value is built into the approximation, $\boldsymbol{\rho}_N$ is continuous at the ends of the subintervals without any additional equations. Since the models are autonomous, the matrices $\mathbf{X}$, $\mathbf{T}$, $\mathbf{H}$ and $\mathbf{Z}$, constructed with $T=\Delta$, are the same on all subintervals and for all parameter values, and the coefficient vector $\mathbf{A}^{(j-1)}$ is used as the initial guess for Newton's method on the $j$th subinterval. On each subinterval, Theorem~\ref{thm:bound} with $T=\Delta$ bounds the deviation of $\boldsymbol{\rho}_N$ from the exact solution starting at $\boldsymbol{\lambda}^{(j)}$, with the moderate factor $(e^{L\Delta}-1)/L$; these local errors are then propagated by the flow of the model, as for any one-step method. In all experiments below, $N=10$ and $\Delta=0.5$, and the reference solutions are computed by MATLAB's \texttt{ode113} with relative tolerance $10^{-13}$ and absolute tolerance $10^{-14}$. The reported maximum errors are evaluated by comparing the piecewise approximation with the numerical reference solution over the prescribed time interval.

\subsection{Global versus piecewise approximation}\label{subsec:global}

Table~\ref{tab:global} compares the global approximation of Section~\ref{sec:method} on $[0,T]$ with the piecewise approximation \eqref{eq:piecewise} for model \eqref{eq:rm} with $K=8$, whose limit cycle has period $13.08$. The error of the global approximation grows rapidly with $T$ and is of order one already for $T=10$, for $N=10$ as well as for $N=20$. This deterioration is associated with the poor conditioning of the collocation matrix $\mathbf{X}\mathbf{T}$ with equally spaced points, whose condition number exceeds $10^{16}$ for long intervals or large $N$, as well as the difficulty of approximating long-time oscillatory solutions using a single polynomial of fixed degree. The piecewise approximation keeps the error below $3\times10^{-11}$ up to $T=200$, that is, over about $15$ periods of the limit cycle. For sufficiently long intervals, the global collocation formulation becomes increasingly ill-conditioned, and Newton's method may fail to satisfy the prescribed convergence criterion. This motivates the use of the piecewise collocation approach, which maintains high accuracy over the longer intervals considered.

\begin{table}[H]
\centering
\caption{Maximum error on $[0,T]$ of the global and the piecewise approximation for model \eqref{eq:rm}, $a=b=c=d=1$, $h=1/2$, $K=8$, $\lambda_1=1.3$, $\lambda_2=0.6$.}\label{tab:global}
\begin{tabular}{rccccc}
\toprule
 & \multicolumn{2}{c}{global, $N=10$} & \multicolumn{2}{c}{global, $N=20$} & piecewise\\
$T$ & error & cond$(\mathbf{X}\mathbf{T})$ & error & cond$(\mathbf{X}\mathbf{T})$ & $N=10$, $\Delta=0.5$\\
\midrule
1   & 3.8e-13 & 4.1e+09 & 4.4e-14 & 1.0e+17 & 8.0e-15\\
5   & 1.3e-04 & 6.3e+10 & 2.8e-08 & 2.3e+22 & 3.3e-13\\
10  & 3.5e+00 & 5.4e+12 & 3.5e+00 & 2.7e+23 & 8.1e-13\\
50  & 5.0e+00 & 2.9e+18 & 5.0e+00 & 5.1e+34 & 7.9e-12\\
200 & 5.0e+00 & 8.6e+24 & 1.5e+01 & 3.4e+46 & 2.9e-11\\
\bottomrule
\end{tabular}
\end{table}

\subsection{Saddle-node: extinction and critical slowing down}\label{subsec:long-sn}

For $H>H_{SN}$ the population reaches zero at the finite time $\kp_{\mathrm{ext}}$ given in Section~\ref{subsec:harv}. Table~\ref{tab:ext} compares $\kp_{\mathrm{ext}}$ with the first zero of the piecewise approximation for $r=K=1$, $\lambda=2$ and decreasing values of $H-H_{SN}$. The extinction time is reproduced to about $10^{-9}$ in all cases, including $H=0.251$, for which the population collapses only after $\kp_{\mathrm{ext}}\approx 97$. As $H\to H_{SN}^+$, the extinction time grows like $(H-H_{SN})^{-1/2}$: the solution spends a long time near $\rho=K/2$, where the equilibria have disappeared. Accordingly, the product $\kp_{\mathrm{ext}}\sqrt{H-H_{SN}}$ in the last column approaches $\pi$.

\begin{table}[H]
\centering
\caption{Extinction time of model \eqref{eq:harv} for $r=K=1$, $\lambda=2$ ($H_{SN}=0.25$): exact value and first zero of the piecewise approximation ($N=10$, $\Delta=0.5$).}\label{tab:ext}
\begin{tabular}{ccccc}
\toprule
$H$ & exact $\kp_{\mathrm{ext}}$ & piecewise & error & $\kp_{\mathrm{ext}}\sqrt{H-H_{SN}}$\\
\midrule
0.400 & 5.757459  & 5.757459  & 1.2e-09 & 2.2299\\
0.300 & 11.507150 & 11.507150 & 1.1e-09 & 2.5731\\
0.260 & 28.776289 & 28.776289 & 1.1e-09 & 2.8776\\
0.255 & 41.775831 & 41.775831 & 1.1e-09 & 2.9540\\
0.251 & 96.681975 & 96.681975 & 1.1e-09 & 3.0574\\
\bottomrule
\end{tabular}
\end{table}

At $H=H_{SN}$ the exponential approach to the equilibrium is replaced by the algebraic decay $\rho(\kp)=1/2+1.5/(1+1.5\kp)$, and the solution is still at distance $9.9\times10^{-3}$ from the equilibrium at $\kp=100$, whereas for $H=0.2$ this distance is below the machine precision (Table~\ref{tab:long}). The maximum errors of the piecewise approximation on $[0,100]$ are approximately $3\times10^{-9}$ in both cases, indicating that the method maintains comparable accuracy for these two parameter values, despite the slower convergence toward the non-hyperbolic equilibrium at $H=H_{\mathrm{SN}}$.

\subsection{Hopf: convergence to equilibrium and the limit cycle}\label{subsec:long-hopf}

Table~\ref{tab:long} also reports the error on $[0,200]$ for model \eqref{eq:rm} with $K=4$, $6$ and $8$. Below the Hopf point ($K=4$), the solution converges to $E^*$ and is at distance $1.6\times10^{-11}$ from it at $\kp=200$. At the Hopf point ($K=6$), the eigenvalues of $J(E^*)$ are purely imaginary, the linear decay rate vanishes, and the solution is still at distance $0.36$ from $E^*$ at $\kp=200$. Beyond the Hopf point ($K=8$), the solution approaches the limit cycle. In all three regimes the error remains below $3\times10^{-11}$, and Newton's method needs between $1.5$ and $3.1$ steps per subinterval on average.

\begin{table}[H]
\centering
\caption{Long-time error of the piecewise approximation ($N=10$, $\Delta=0.5$), distance from the equilibrium at the final time $T$, and mean number of Newton steps per subinterval. For model \eqref{eq:harv} the equilibrium is $\rho_+$, for model \eqref{eq:rm} it is $E^*$.}\label{tab:long}
\begin{tabular}{llcccc}
\toprule
Model & Parameter & $T$ & max.\ error on $[0,T]$ & distance at $T$ & Newton steps\\
\midrule
\eqref{eq:harv} & $H=0.20$ & 100 & 2.9e-09 & $<10^{-16}$ & 0.97\\
                & $H=0.25$ (fold) & 100 & 3.2e-09 & 9.93e-03 & 2.10\\
\eqref{eq:rm}   & $K=4$ & 200 & 8.2e-13 & 1.56e-11 & 1.54\\
                & $K=6$ (Hopf) & 200 & 9.1e-13 & 3.61e-01 & 3.00\\
                & $K=8$ & 200 & 2.9e-11 & 3.51e+00 & 3.10\\
\bottomrule
\end{tabular}
\end{table}

\begin{figure}[H]
\centering
\includegraphics[width=\textwidth]{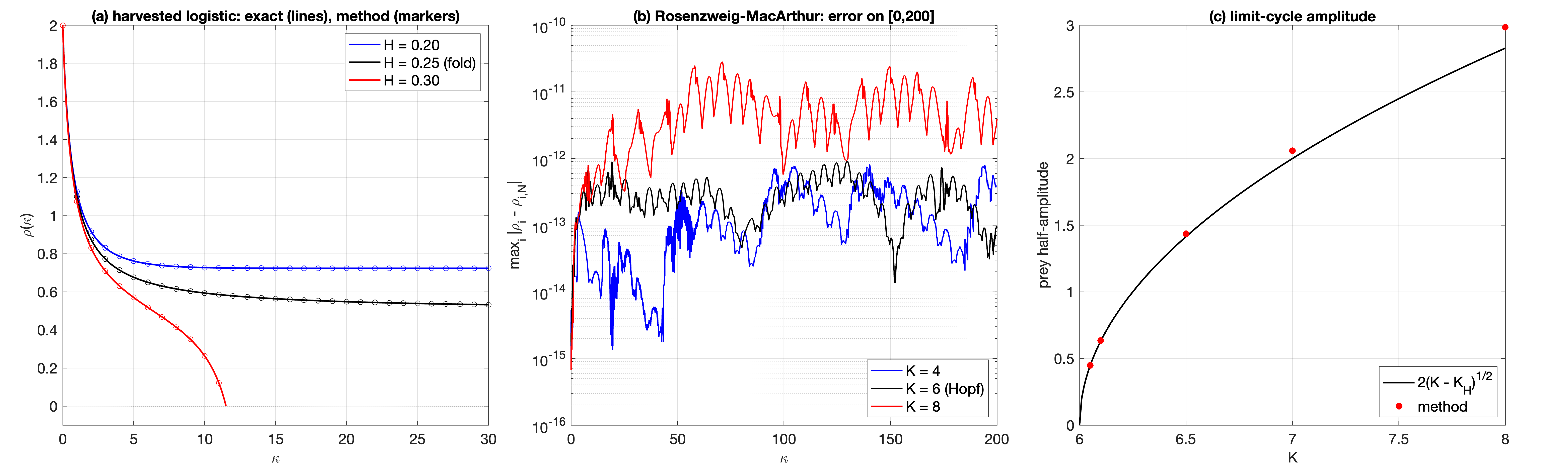}
\caption{Long-time results of the piecewise method ($N=10$, $\Delta=0.5$). (a) Model \eqref{eq:harv} with $r=K=1$, $\lambda=2$: exact solution (lines) and piecewise approximation (markers) below ($H=0.20$), at ($H=0.25$) and beyond ($H=0.30$) the saddle-node bifurcation. (b) Error of the piecewise approximation for model \eqref{eq:rm} on $[0,200]$ for $K=4$, $6$ and $8$. (c) Prey half-amplitude of the limit cycle computed by the method, compared with $2\sqrt{K-K_H}$.}\label{fig:long}
\end{figure}

Finally, the piecewise approximation is used to compute the period and the prey half-amplitude of the limit cycle for $K>K_H$. The solution is started near the cycle, at $(2+2\sqrt{K-K_H},\rho_2^*)$, integrated up to $T=2000$ for $K\le 6.1$ and up to $T=600$ otherwise, and the period is the mean time between the last upward crossings of $\rho_1=\rho_1^*$. Table~\ref{tab:cycle} shows that the period and the half-amplitude agree with the reference solution to within $10^{-11}$. As $K\to K_H^+$, the half-amplitude divided by $\sqrt{K-K_H}$ approaches $\sqrt{2\rho_1^*}=2$ and the period approaches $2\pi\sqrt3\approx10.88$, the values predicted by the normal form \eqref{eq:amp} in Section \ref{subsec:rm}. Thus the amplitude law obtained from the first Lyapunov coefficient \eqref{eq:l1}, including its constant, is recovered by the method itself. Figure~\ref{fig:long} summarizes these results.

\begin{table}[H]
\centering
\small
\setlength{\tabcolsep}{4pt}
\caption{Period and prey half-amplitude of the limit cycle of model \eqref{eq:rm} ($a=b=c=d=1$, $h=1/2$, $K_H=6$): reference solution and piecewise approximation ($N=10$, $\Delta=0.5$).}\label{tab:cycle}
\begin{tabular}{ccccccccc}
\toprule
 & \multicolumn{3}{c}{period} & \multicolumn{3}{c}{half-amplitude} & \\
$K$ & reference & piecewise & difference & reference & piecewise & difference & half-ampl.$/\sqrt{K-K_H}$\\
\midrule
6.05 & 10.935748 & 10.935748 & 1.0e-11 & 0.447926 & 0.447926 & 1.6e-13 & 2.0032\\
6.10 & 10.988809 & 10.988809 & 6.8e-13 & 0.634484 & 0.634484 & 1.8e-12 & 2.0064\\
6.50 & 11.416989 & 11.416989 & 2.8e-12 & 1.436047 & 1.436047 & 1.8e-13 & 2.0309\\
7.00 & 11.961279 & 11.961279 & 1.7e-12 & 2.059346 & 2.059346 & 1.8e-13 & 2.0593\\
8.00 & 13.078099 & 13.078099 & 3.4e-13 & 2.986745 & 2.986745 & 2.1e-12 & 2.1119\\
\bottomrule
\end{tabular}
\end{table}

\section{Conclusion}\label{sec:conclusion}

In this paper, an integral collocation matrix method has been developed for continuous population models of single and interacting species whose parameters cross bifurcation values. The first derivative of the solution is expanded in Boubaker polynomials and the solution is recovered by exact integration. As a result, the initial conditions are satisfied exactly without replacing any equation of the algebraic system, while the polynomial evaluation and integration matrices are independent of the model parameters. Parameter dependence enters through the nonlinear model equations and their Jacobians. A residual-based error estimation has also been presented.

The logistic and Lotka--Volterra models were embedded in the harvested logistic and Rosenzweig--MacArthur families, for which a saddle-node bifurcation at $H_{SN}=rK/4$, a transcritical bifurcation at $K_T$ and a supercritical Hopf bifurcation at $K_H$ were established analytically. For the classical models, the method was compared with the Bessel, Pell--Lucas and Galerkin collocation methods and with the Adomian decomposition and homotopy perturbation methods, and it gave smaller or comparable errors for both the prey and the predator (Tables~\ref{tab:1}--\ref{tab:4}, \ref{tab:7} and \ref{tab:8}). The estimated errors were of the same order as the actual errors (Table~\ref{tab:5}). For the extended families, the accuracy of the method on $[0,1]$ was essentially unaffected below, at and beyond the bifurcation values (Tables~\ref{tab:sn} and \ref{tab:hopf}), even though the equilibria lose hyperbolicity there, and in parameter sweeps across the bifurcation values the solution at the preceding parameter value reduced the number of Newton steps by about $25$--$40\%$ (Table~\ref{tab:sweep}). Over longer time intervals, the global formulation tested here becomes inaccurate and may encounter nonlinear solver convergence difficulties, whereas a piecewise version of the method, which uses the same matrices on every subinterval, reproduced the extinction times beyond the saddle-node bifurcation, the slow approach to the non-hyperbolic equilibria, and the period and amplitude of the limit cycle beyond the Hopf bifurcation with errors of order $10^{-9}$ or smaller (Tables~\ref{tab:global}--\ref{tab:cycle}).

These properties make the method suitable for parameter studies of population models near qualitative changes in their dynamics. Natural extensions include the computation of limit cycles directly as periodic boundary value problems with the integral collocation formulation, an adaptive choice of $N$ and $\Delta$ based on the residual bound of Theorem~\ref{thm:bound}, and the application of the method to models with delays, fractional derivatives or more than two interacting species.

\section*{Declarations}

\noindent\textbf{Conflict of interest} The authors declare that there are no conflicts of interest with regard to the publication of this paper. 

\noindent\textbf{Contributions} The authors are listed in alphabetical order, not according to their contributions.

\noindent\textbf{Data availability.} No external datasets were used in this study. The numerical results were generated from the mathematical models and computational parameters described in the manuscript.


\end{document}